\documentclass[12pt]{amsart} 

\usepackage{verbatim, amssymb, enumitem, mathtools,mathrsfs}

\usepackage[breaklinks=true,colorlinks=true,linkcolor=blue,citecolor=red,urlcolor=blue,psdextra,pdfencoding=auto]{hyperref}
\allowdisplaybreaks
\hypersetup{bookmarksdepth=3}

\usepackage{orcidlink}
\usepackage{tabularx}

\renewcommand \a{\alpha}

\newcommand \la{\lambda}

\newcommand \id{\mathrm{id}}
\newcommand \br{\mathbb{R}}
\newcommand \bc{\mathbb{C}}
\newcommand \bh{\mathbb{H}}
\newcommand \bo{\mathbb{O}}
\newcommand \F{\mathbb{F}}
\newcommand \Z{\mathbb{Z}}

\newcommand \rk{\operatorname{rk}}

\renewcommand \Re{\operatorname{Re}}
\newcommand \Span{\operatorname{Span}}
\newcommand \Tr{\operatorname{Tr}}
\newcommand \SO{\mathrm{SO}}
\newcommand \SU{\mathrm{SU}}
\newcommand \SL{\mathrm{SL}}
\newcommand \Sp{\mathrm{Sp}}
\newcommand \Ff{\mathrm{F}_4}
\newcommand \Spin{\mathrm{Spin}}
\newcommand \rJ{\mathrm{J}}

\newcommand \cB{\mathcal{B}}

\newcommand \cE{\mathcal{E}}

\newcommand \cV{\mathcal{V}}

\newcommand \cH{\mathcal{H}}
\newcommand \cL{\mathcal{L}}

\newcommand \cK{\mathcal{K}}

\newcommand \cS{\mathcal{S}}
\newcommand \cQ{\mathcal{Q}}

\newcommand \scV{\mathscr{V}}
\newcommand \scH{\mathscr{H}}

\newcommand \sK{\mathsf{K}}
\newcommand \sS{\mathsf{S}}
\newcommand \sL{\mathsf{L}}
\newcommand \sT{\mathsf{T}}
\newcommand \sW{\mathsf{W}}
\newcommand \sQ{\mathsf{Q}}
\newcommand \sO{\mathsf{O}}
\newcommand \sE{\mathsf{E}}

\newcommand\g{\mathfrak g}

\newcommand\h{\mathfrak h}

\newcommand\m{\mathfrak m}
\newcommand \so{\mathfrak{so}}
\newcommand \spg{\mathfrak{sp}}

\newcommand \slg{\mathfrak{sl}}
\newcommand \ug{\mathfrak{u}}

\renewcommand\t{\mathfrak t}

\newcommand \ir{\mathrm{i}}

\newcommand \Sym{\operatorname{Sym}}

\newcommand \ad{\operatorname{ad}}
\newcommand \Ad{\operatorname{Ad}}

\newcommand \pd{\partial}
\newcommand{\on}{\overline{\nabla}}
\newcommand{\od}{\overline{\delta}}
\newcommand{\oi}{\overline{\iota}}
\newcommand{\ot}{\overline{\tau}}
\newcommand{\orJ}{\overline{\rJ}}
\newcommand \ocS{\overline{\mathcal{S}}}

\newcommand \<{\langle}
\renewcommand \>{\rangle}
\newcommand \ip{\<\cdot,\cdot\>}

\newcommand \GL{\mathrm{GL}}

\newtheorem{theorem}{Theorem}
\newtheorem{theorema}{Theorem}

\newtheorem*{theorem*}{Theorem}
\newtheorem{corollary}{Corollary}
\newtheorem*{corollary*}{Corollary}
\newtheorem*{conj*}{Conjecture}
\newtheorem{lemma}{Lemma}
\newtheorem{proposition}{Proposition}
\newtheorem*{prop*}{Proposition}

\theoremstyle{definition}

\newtheorem*{definition*}{Definition}

\theoremstyle{remark}
\newtheorem{remark}{Remark}
\newtheorem{question}{Question}

\newtheorem*{notation*}{Notation Convention}
\newtheorem*{algorithm*}{Algorithm}
\newtheorem*{example*}{Example}
\newtheorem{observation}{Observation}

\begin{document}

\title{Killing tensor fields on symmetric spaces}

\author{Vladimir Matveev \orcidlink{0000-0002-2237-1422}}
\address{Fakult\"{a}t f\"{u}r Mathematik und Informatik\\ Friedrich-Schiller-Universit\"{a}t\\ 07737 Jena, Germany}
\email{vladimir.matveev@uni-jena.de}
	
\author{An Ky Nguyen \orcidlink{0009-0001-8929-7060}}
\address{Department of Mathematical and Physical Sciences\\ La Trobe University\\ Melbourne, Victoria 3086, Australia}
\email{AnKy.Nguyen@latrobe.edu.au}
	
\author{Yuri Nikolayevsky \orcidlink{0000-0002-9528-1882}}
\address{Department of Mathematical and Physical Sciences\\ La Trobe University\\ Melbourne, Victoria 3086, Australia}
\email{y.nikolayevsky@latrobe.edu.au}
	
\thanks{The first and the third authors were partially supported by ARC Discovery grant DP210100951. The first author was partially supported by the DFG project 529233771. The third author expresses his gratitude to the organisers of the conference ``Conformal geometry, Einstein manifolds, and minimal submanifolds''.}

\subjclass[2020]{53C35, 53B20, 53D25}

\keywords{Killing tensor field, Symmetric space}

\begin{abstract}
A Killing tensor field on a Riemannian manifold corresponds to a first integral of the geodesic flow which is polynomial in the momenta. In this report, we present a summary of a series of papers on Killing tensors on symmetric spaces. Some very recent results include a complete classification of quadratic Killing tensors on classical symmetric spaces and a classification of Killing tensors of any rank on the quaternionic projective spaces. We outline several open questions for future research.
\end{abstract}

\maketitle

\tableofcontents

\section{Introduction}
\label{s:intro}

This report summarises a series of papers by the authors and O.~Dearricott and expands the results presented in the talk by the third author at the ICM 2026 satellite conference ``Conformal geometry, Einstein manifolds, and minimal submanifolds'' in July 2026 at Pennsylvania State University.

The study of Killing tensor fields, especially on symmetric and homogeneous spaces, is a vibrant and quickly evolving area in the overlap of differential geometry, Lie theory and overdetermined geometric PDE. As one may see from the bibliography, several influential papers on the topic have been either published or posted as preprints in the past several years.

We emphasise that this report is not, and does not claim to be, a comprehensive survey on the topic.  We believe that the results presented below give a complete and accurate exposition of the state of the art on the decomposability of Killing tensor fields on symmetric spaces, as of today. At the same time, we leave out several fast-developing, beautiful avenues of research. An incomplete list includes the remarkable approach developed in~\cite{EL}, \cite{GL} and~\cite{BCEG} based on the prolongation of overdetermined systems of geometric PDE, the study of conformal Killing tensor fields, including the deep results of~\cite{HMS1}, the research on Killing tensor fields on tori, homogeneous spaces and Lie groups~\cite{HMS2}, \cite{BdBM}, \cite{dBM1}, \cite{dBM2}, and several others.

Some of the results in this report are still at different stages of publication; for example, Theorem~\ref{ta:classic} is completely new. Some other results have already appeared. In most proofs below, we only give sketches or highlight the underlying ideas, referring the reader to the bibliography for the omitted technical details.

\subsection{Definitions and motivation}
\label{ss:defs}

A \emph{covariant Killing tensor field} $L=L(x)_{i_1\dots i_d}$ of rank $d \ge 1$ on a Riemannian manifold $(M,ds^2=\sum_{i,j} g_{ij}dx^i dx^j)$ is a covariant symmetric tensor field that satisfies the Killing equation
\begin{equation}\label{eq:defK}
  L_{(i_1\dots i_d,j)}=0,
\end{equation}
where the comma denotes the covariant derivative and the parentheses denote the symmetrisation by all indices. This definition is equivalent to the fact that the function $\xi\in T_xM \mapsto \sum_{i_1, \dots, i_d} L(x)_{i_1\dots i_d} \xi^{i_1} \cdots \xi^{i_d}$, which is polynomial in the velocities, is a first integral of the geodesic flow of $(M,ds^2)$: for any naturally parameterised geodesic $s \mapsto \gamma(s)$ of $(M,ds^2)$, the function $s \mapsto \sum_{i_1, \dots, i_d} L(\gamma(s))_{i_1\dots i_d} (\dot{\gamma}(s))^{i_1} \cdots (\dot{\gamma}(s))^{i_d}$ is constant. Another equivalent definition is as follows. A contravariant symmetric tensor field $K$ of rank $d$ defines a function $\cK$ on the cotangent bundle $T^*M$ which is a homogeneous polynomial of degree $d$ in the momenta $p_i$. For the contravariant metric tensor $g^{ij}$, this construction gives twice the Hamiltonian $\cH= \frac12 \sum_{i,j} g^{ij}p_ip_j$. A contravariant symmetric tensor field $K$ is Killing if and only if the corresponding function $\cK$ on $T^*M$ \emph{Poisson commutes} with the Hamiltonian (see Subsection~\ref{ss:Kt}). It is well known that a contravariant tensor field $K$ is Killing if and only if the corresponding covariant tensor field $K^\flat$ is.

Contravariant Killing tensor fields of rank $d=1$ are called \emph{Killing vector fields}. It is well known that a vector field is Killing if and only if its local flow consists of isometries. We know no such nice geometric description for Killing tensor fields of rank $d \ge 2$.

The space of all contravariant Killing tensor fields on $(M,ds^2)$ forms an associative, commutative, graded algebra $\sK(M)$ with respect to the symmetric tensor product. It contains a subalgebra $\sS(M)$ generated by Killing vector fields. The elements of $\sS(M)$ are called \emph{decomposable}.

A general Riemannian manifold may have indecomposable Killing tensor fields, even if one disregards polynomials in the metric tensor (although, for a generic metric, there are no Killing tensor fields other than such polynomials~\cite{KM}). A classical example is the $2$-dimensional Liouville metric $ds^2=(\la(x)+\mu(y)) (dx^2 + dy^2)$, which admits quadratic Killing tensor fields not proportional to the metric, but, for generic $\la$ and $\mu$, has trivial isometry group. On the other hand, any Killing tensor field on a simply connected space of constant curvature is decomposable and the structure of the algebra of Killing tensor fields is completely understood; see Section~\ref{s:const}.

In this report, we study the structure of the space of Killing tensor fields on a Riemannian symmetric space. This study is partially motivated by and gives some answers to \cite[Question~3.9]{BMMT}: ``\emph{Is every Killing tensor field on a symmetric space decomposable?}'' The choice of this particular class of Riemannian manifolds, the symmetric spaces, is not random. Firstly, symmetric spaces are the next class of Riemannian spaces, in order of complexity, after spaces of constant curvature. Symmetric spaces have a very large isometry group, and hence a very rich algebra of decomposable Killing tensor fields. Moreover, a symmetric space can be viewed as a test laboratory for a general theory of Killing tensors, viewed from the perspective of the geometric theory of PDEs. Indeed, the equation \eqref{eq:defK} is of finite type and closes after $d$ prolongations; see, e.g.,~\cite[Theorem~4.3]{Tho} and \cite{EL,MSS}. Therefore, a Killing tensor field of rank $d$ is completely determined by its $d$-th jet at a single point. Further prolongations give the integrability conditions, which form a system of algebraic relations on the $d$-jet whose coefficients depend on the curvature of the metric and its covariant derivatives. In the constant curvature case, these algebraic relations vanish identically \cite{Tho}, and for a general metric they are almost unmanageable for $d>2$; see, e.g.,~\cite[Appendix~A]{WT}. However, on locally symmetric spaces, the covariant derivatives of the curvature vanish, so the integrability conditions depend only on the curvature tensor and can be calculated explicitly; see, e.g., Theorem \ref{t:quadratic} and Proposition \ref{p:top}.

\subsection{Structure and main results}
\label{ss:results}

We give necessary background on Killing tensor fields and symmetric spaces in Section~\ref{s:prel}.

Section~\ref{s:const} deals with Killing tensor fields on spaces of constant curvature. The main result of that section is given in the following theorem known since the 1980s.

\begin{theorema}[{\cite[Theorem~4.5]{Tho}, \cite{Tak}, \cite[Theorem~2.3]{ST1}, \cite[Chapter~4]{Del}}] \label{ta:KTconst}
  Any Killing tensor field on a simply connected Riemannian space of constant curvature is decomposable.
\end{theorema}

Further, in Section~\ref{s:rk1} we study the algebra of Killing tensor fields on rank $1$ symmetric spaces of non-constant curvature. The results are summarised in the following theorem (it suffices to establish them only in the compact case; see Theorem~\ref{ta:prodanddual} below).

\begin{theorema} \label{ta:KTrk1}
\leavevmode
\begin{enumerate}[label=\emph{(\alph*)},ref=\alph*]

    \item \label{it:cpnintro}
    Any Killing tensor field on $\bc P^m$ is decomposable~\cite[Corollary~5]{East}, \cite[Theorem~2.2]{ST2}, \cite[Theorem~2]{DN}.

    \item \label{it:hp2intro}
    Any Killing tensor field on $\bh P^2$ is decomposable~\cite[Theorem~1]{DN}.

    \item \label{it:hpnintro}
    For $m \ge 3$, the space of quadratic Killing tensor fields on $\bh P^m$ contains a nontrivial subspace complementary to the subspace of decomposable ones~\cite[Section~2]{MN1}, \cite[Theorem~4(b)]{MN3}. The algebra of Killing tensor fields on $\bh P^m, \, m \ge 3$, is generated by the elements of that subspace and the Killing (co-)vector fields~\cite[Theorem~1]{DN}.

    \item \label{it:op2intro}
    The space of quadratic Killing tensor fields on $\bo P^2$ contains a nontrivial subspace complementary to the subspace of decomposable ones~\cite[Theorem~2]{MN1}, \cite[Theorem~4(c)]{MN3}.
\end{enumerate}
\end{theorema}

The subspaces in~\eqref{it:hpnintro} and~\eqref{it:op2intro} are certain irreducible modules and are constructed explicitly.

In Section~\ref{s:kts} we give a presentation of the Hamiltonian and of the Killing tensor fields on symmetric spaces in geodesic normal coordinates. It has several important benefits. Firstly, one can reduce the study of Killing tensor fields on globally symmetric spaces to that on compact irreducible ones:

\begin{theorema} [Theorems~\ref{t:prod} and~\ref{t:dual}] \label{ta:prodanddual}
\leavevmode
  Let $(M,g)=(M_0,g_0) \times (M_1,g_1) \times \dots \times (M_m,g_m)$ be the de Rham decomposition of a connected, simply connected, globally symmetric space $(M,g)$, where $(M_0,g_0)$ is Euclidean and $(M_i,g_i)$ are irreducible for $i=1, \dots, m$. Then $\sK(M) = \sK(M_0) \otimes \sK(M_1) \otimes \dots \otimes \sK(M_m)$.

  Let $(M,g)$ and $(M',g')$ be the dual connected, simply connected, globally symmetric spaces. Then the complexifications $\sK(M) \otimes \bc$ and $\sK(M') \otimes \bc$ are isomorphic complex, associative, commutative, graded algebras.
\end{theorema}

Further in Section~\ref{s:kts}, we introduce the \emph{top slot} Killing tensor fields. A Killing tensor field of rank $d$ is uniquely determined by its $d$-th jet at a point~\cite[Theorem~4.3]{Tho}. We say that a Killing tensor field of rank $d$ is \emph{top slot} at a point $x \in M$ if its $(d-1)$-st jet at $x$ is zero.\footnote{This terminology follows~\cite{MN3}. In tractor calculus, the \emph{top slot} of a section of a tractor bundle usually refers to its projecting component; for the prolongation of the Killing equation (see~\cite{BCEG,GL}), this component is the Killing tensor field itself, that is, the lowest-order part of its jet. In the present report, the term refers to the opposite end of the jet: at the point $x$, only the component of the highest order $d$ may be nonzero.} For example, a Killing vector field is top slot at a point at which its value is zero. A remarkable property of the top slot Killing tensor fields (of rank $d$) on a symmetric space is the fact that in their Taylor expansion in geodesic normal coordinates centred at $x$, not only the terms of degree less than $d$ are absent (which is the definition), but also the terms of degree \emph{greater} than $d$. Hence a top slot Killing tensor field is uniquely determined by a single constant tensor of type $(0,2d)$ on $T_xM$. In Proposition~\ref{p:top}, we obtain necessary and sufficient conditions for such a constant tensor to give rise to a Killing tensor field on $M$ in the form of a system of $d+1$ linear equations whose coefficients depend on the curvature tensor of $M$; see the equations below for $d=2$.

In Section~\ref{s:quadratic} we apply this machinery to \emph{quadratic} Killing tensor fields. We show that, for a compact irreducible symmetric space $M$, the linear span of the top slot quadratic Killing tensor fields taken at different points of $M$ is the whole space of quadratic Killing tensor fields, and hence the latter space is completely determined by the solution space of the linear system
\begin{gather*}
  K_2(X,X,X,P)=0, \\
  K_2(X,X,P,R(X,P)P)=K_2(P,P,X,R(P,X)X), \\
  K_2(X,X,R(X,P)P,R(X,P)P)=K_2(P,P,R(P,X)X,R(P,X)X),
\end{gather*}
for all $X, P \in T_xM$, on a $(0,4)$ tensor $K_2$ on $T_xM$, where $R$ is the curvature tensor at the point $x$.


From this system of equations, using induction and some computer-aided calculations for lower dimensions, we prove the following main result:

\begin{theorema} [{\cite[Theorem~1]{MNN}, \cite{NN1}, \cite{NN2}}] \label{ta:classic}
  Any \emph{quadratic} Killing tensor field on an irreducible \emph{classical} symmetric space other than $\bh P^m$ and $\bh H^m, \, m \ge 3$, is decomposable.
\end{theorema}

The above system can be also solved for some low-dimensional \emph{exceptional} irreducible symmetric spaces; in particular, all quadratic Killing tensor fields on the spaces $\mathrm{G}_2$ and $\mathrm{G}_2/\SO(4)$ are decomposable (the details will appear elsewhere).

We summarise the known results in Table~\ref{tab:KT}. 
  \begin{table}[htbp]
    \centering
    \caption{Algebra of Killing tensors on symmetric spaces.}
    \label{tab:KT}
    \renewcommand{\arraystretch}{1.4}
    \begin{tabularx}{0.98\textwidth}{|m{3cm}|p{7cm}|X|}
\hline
Symmetric space & What is known & Reference \\
\hline
Reducible & The algebra of Killing tensors is the graded tensor product of the algebras of Killing tensors on the factors & \cite{MN2, MN3} \\
\hline
Dual spaces & The complexifications of the algebras of Killing tensors are isomorphic & \cite{MN3} \\
\hline
Constant curvature (simply connected) & All Killing tensors are decomposable & \cite{Tho, Tak, ST1, Del} \\
\hline
$\bc P^m$ & All Killing tensors are decomposable & \cite{ST2, East, DN}\\
\hline
$\bh P^2$ & All Killing tensors are decomposable & \cite{DN} \\
\hline
$\bh P^m, \, m \ge 3$ & {Irreducible $\Sp(m+1)$-module $\sQ$ of indecomposable quadratic Killing tensors. \newline The algebra of Killing tensors is generated by $\sQ$ and Killing vector fields} & \cite{MN1} \newline \newline \cite{DN} \\
\hline
$\bo P^2$ & {Irreducible $\Ff$-module $\sO$ of dimension $26$ of indecomposable quadratic Killing tensors. \newline The space of quadratic Killing tensors is spanned by $\sO$ and decomposable quadratic Killing tensors} & \cite{MN1} \newline \newline \newline \cite{MN3} \\
\hline
Classical irreducible symmetric spaces except for $\bh P^m$ and $\bh H^m, \, m \ge 3$ & Quadratic Killing tensors are decomposable & \cite{MNN,NN1,NN2}\\
\hline
$\mathrm{E}_6 / \Ff$ & {Irreducible $\mathrm{E}_6$-module $\sE$ of dimension $78$ of indecomposable quadratic Killing tensors. \newline The space of quadratic Killing tensors is spanned by $\sE$ and decomposable quadratic Killing tensors} &\cite{EL} \\
\hline
$\mathrm{G}_2, \mathrm{G}_2/\SO(4)$ & Quadratic Killing tensors are decomposable & in preparation\\
\hline
  \end{tabularx}
  \end{table}

\section{Preliminaries}
\label{s:prel}

\subsection{Killing tensor fields}
\label{ss:Kt}

Let $(M,g)$ be a connected Riemannian manifold of dimension $n$. Let $(x^1, \dots, x^n)$ be local coordinates defined on a connected neighbourhood $U \subset M$, and let $(p_1, \dots, p_n)$ be the corresponding momenta, the functions on $T^*U$ defined by $p_i(x,\omega) = \omega(\partial/\partial x^i)$ for $x \in U$ and $\omega \in T^*_xM$.

The \emph{Poisson bracket} of differentiable functions $f$ and $h$ on $T^*M$ is defined by
\begin{equation}\label{eq:Poissonbr}
  \{f, h\} = \sum_{i=1}^{n} \Big(\frac{\pd f}{\pd x^i} \frac{\pd h}{\pd p_i} - \frac{\pd h}{\pd x^i} \frac{\pd f}{\pd p_i}\Big).
\end{equation}

The curvature tensor is defined by $R(X,Y,Z,V)=\<R(X,Y)Z,V\>=\<(\nabla_X \nabla_Y - \nabla_Y \nabla_X - \nabla_{\nabla_XY - \nabla_YX})Z, V\>$, where $\nabla$ is the Levi-Civita connection and $\ip$ is the inner product defined by $g$. For $x \in M$ and $X \in T_xM$, the \emph{Jacobi operator} $R_X$ is a symmetric operator on $T_xM$ defined by $R_X Y =R(Y,X)X$.

For $d \ge 1$, let $\sK^d(M)$ be the space of contravariant Killing tensor fields on $(M,g)$ of rank $d$; we formally define $\sK^0(M) = \br$. The following facts are well known (most of them can be found e.g. in~\cite{Tho}).
\begin{enumerate}[label={Fact \arabic*.},ref=\arabic*]
  \item \label{it:ffindim}
  For any $d \ge 0$, an element of $\sK^d(M)$ is uniquely determined by its $d$-th jet at any point of $M$. In particular, the space $\sK^d(M)$ is finite-dimensional.

  \item \label{it:fgerm}
  Every space $\sK^d(M)$ is a $G$-module and a $\g$-module, where $G$ is the full isometry group of $M$ and $\g$ its Lie algebra.

  \item \label{it:fsym}
  If $K^1 \in \sK^{d_1}(M)$ and $K^2 \in \sK^{d_2}(M)$, then $K^1 \odot K^2 \in \sK^{d_1+d_2}(M)$, where $K^1 \odot K^2$ is the full symmetrisation of the tensor product $K^1 \otimes K^2$, so that the space $\sK(M)$ is a graded associative, commutative algebra relative to $\odot$.

  \item \label{it:fpoisson}
  If $K^1 \in \sK^{d_1}(M)$ and $K^2 \in \sK^{d_2}(M)$, then $\{K^1,K^2\} \in \sK^{d_1+d_2-1}(M)$, where $\{K^1,K^2\}$ denotes the symmetric tensor field whose function on $T^*M$ is the Poisson bracket~\eqref{eq:Poissonbr} of the functions corresponding to $K^1$ and $K^2$ (with this sign convention, $\{K^1,K^2\}$ is the negative of the Schouten bracket, the extension of the Lie bracket of vector fields).

  \item \label{it:fanaly}
  If $(M,g)$ is analytic, then any element of $\sK(M)$ also is.

  \item \label{it:ftg}
  The restriction of a (covariant) Killing tensor field to a totally geodesic submanifold is Killing.

  \item \label{it:fext}
  Let $M$ be a simply connected homogeneous space and let $U \subset M$ be a connected open subset. If $K' \in \sK^d(U)$ for some $d \ge 1$, then there exists a unique $K \in \sK^d(M)$ whose restriction to $U$ coincides with $K'$~\cite[Lemma~1]{MN3}.
\end{enumerate}

By Fact~\ref{it:fext}, when working with Killing tensor fields on a simply connected globally symmetric space, we can restrict ourselves to a small neighbourhood. 

For $d \ge 1$, denote $\sS^d(M)$ the linear span of the $d$-th symmetric products of the Killing vector fields, the space of decomposable elements of $\sK^d(M)$. Clearly, $\sS^d(M)$ is a finite-dimensional $G$-module.

The algebra of symmetric contravariant tensor fields equipped with the symmetric tensor product is isomorphic, as a graded, associative, commutative algebra, to the algebra of functions on $T^*M$ polynomial in the momenta. By the definition of the bracket in Fact~\ref{it:fpoisson}, this isomorphism is also an isomorphism of Lie algebras.

\begin{notation*}
From now on, we adopt the following notational convention: for a contravariant tensor field, we use a capital Roman letter (e.g., $K$), and for the corresponding function on $T^*M$, the same letter in calligraphic script (respectively, $\cK$). In some sections, it will be more convenient to work with covariant tensors, and with vector fields instead of covector fields. To avoid overloading the notation we will use the same notation for objects obtained from one another by musical isomorphisms where it does not create ambiguity; the type of tensor we are working with will be clear from the context. Likewise, where it creates no ambiguity we will freely interchange subscripts and superscripts (for example, $x^i$ and $x_i$). We do not use the summation convention: all sums are written explicitly.   
\end{notation*}

\subsection{Symmetric spaces}
\label{ss:symsp}

General references for the theory of symmetric spaces are the books~\cite{Hel,WJ}.

Let $(M,g)$ be a simply connected Riemannian globally symmetric space of dimension $n \ge 3$, with the presentation $M=G/H$, where $G$ is the connected component of the full isometry group of $M$, $H$ is the isotropy subgroup at the point $o \in M$, which is the coset $eH$, where $e \in G$ is the identity element. We denote $\g$ and $\h$ the Lie algebras of $G$ and $H$ respectively, and we identify $T_oM$ with the $\h$-module $\m \subset \g$ orthogonal to $\h$ relative to the Killing form of $\g$. One has the following Cartan decomposition: $\g = \h \oplus \m$.

We have $R(X,Y)Z=-[[X,Y],Z]$ for $X,Y,Z \in \m$. In particular, the Jacobi operator is given by $R_X Y = -\ad_X^2 Y$ for $X,Y \in \m$, where $\ad_T T' = [T,T']$ for $T,T' \in \g$.

A subspace $\m' \subset \m$ closed under $R$ (that is, such that $[[\m',\m'],\m'] \subset \m'$) is called a \emph{Lie triple system}. Lie triple systems $\m' \subset \m$ are in one-to-one correspondence with complete, connected, totally geodesic submanifolds of $M$ passing through the point $o$, the correspondence being given by $\m' \mapsto \exp_o(\m')$. A maximal abelian subspace $\t \subset \m$ is called a \emph{Cartan subspace}. Cartan subspaces of irreducible symmetric spaces are pairwise conjugate by the isotropy action of the group $H$ on $\m$; their common dimension is called the \emph{rank} of $M$. Cartan subspaces are trivially Lie triple systems; if $M$ is of compact type, the corresponding totally geodesic submanifolds are maximal flat tori.

\section{Killing tensor fields on spaces of constant curvature}
\label{s:const}

The following result is well known (since the 1980s) and has several independent proofs~\cite[Theorem~4.5]{Tho}, \cite{Tak}, \cite[Theorem~2.3]{ST1}, \cite[Chapter~4]{Del}.

\begin{theorem} \label{t:KTconst}
  Any Killing tensor field on a simply connected Riemannian space of constant curvature is decomposable.
\end{theorem}


The assumption of simple connectedness cannot be dropped: a compact hyperbolic manifold admits no nonzero Killing vector fields, as its Ricci curvature is negative, while its metric tensor is a nonzero Killing tensor field.

Most proofs are based on the dimension count: from the integrability conditions for equation~\eqref{eq:defK} one obtains that for an \emph{arbitrary} Riemannian manifold $M^n$ one has
\begin{equation}\label{eq:dimKd}
\dim \sK^d(M^n) \le \frac{(n + d -1)! \, (n + d)!}{(n - 1)! \, n! \, d! \, (d + 1)!}
\end{equation}
(cf. Fact~\ref{it:ffindim}), and then shows that the space of decomposable Killing tensor fields of rank $d$ has at least the dimension given on the right-hand side of~\eqref{eq:dimKd}, so that
\begin{equation}\label{eq:dimKdconst}
\dim \sK^d(\br^n) = \dim \sK^d(S^n) = \dim \sK^d(H^n) =  \frac{(n + d -1)! \, (n + d)!}{(n - 1)! \, n! \, d! \, (d + 1)!}.
\end{equation}


The following proof is probably the most elementary one and is based on the ideas of~\cite{Tho}.

We first establish the following.

\begin{theorem} \label{t:KTRn}
  Any Killing tensor field on $\br^n$ is decomposable.
\end{theorem}
\begin{proof}
  Let $x_i$ be Cartesian coordinates on $\br^n$ and $p_i$ the corresponding momenta. We first show that the components of the covariant tensor field $K(x) \in \sK^d(\br^n)$ are polynomials in $\{x_i\}$ of degree at most $d$. To see this, one proves by induction on $k=0, \dots, d$ that $K_{i_1 \dots i_k(j_1\dots j_{d-k},j_{d-k+1} \dots j_{d+1})}=0$. For $k=0$, this is equation~\eqref{eq:defK}, and the induction step follows from the calculation
  \begin{align*}
    0 & = K_{i_1 \dots i_k((j_1\dots j_{d-k},j_{d-k+1} \dots j_{d+1})i_{k+1})} = K_{i_1 \dots i_k(j_1\dots j_{d-k},j_{d-k+1} \dots j_{d+1}i_{k+1})}  \\
      & = \frac{k+2}{d+2} \, K_{i_1 \dots i_k(j_1\dots j_{d-k},j_{d-k+1} \dots j_{d+1})i_{k+1}} + \frac{d-k}{d+2} \, K_{i_1 \dots i_ki_{k+1}(j_1\dots j_{d-k-1},j_{d-k} \dots j_{d+1})}.
  \end{align*}
  Then the claim follows when $k=d$.

  Moreover, from~\eqref{eq:defK} it follows that every component of $K(x) \in \sK^d(\br^n)$ homogeneous in $\{x_i\}$ also belongs to $\sK^d(\br^n)$. Let $\cL^d_k$ be the space of the functions $\cK=\cK(x,p)$ on $T^*\br^n$ obtained from the elements of $\sK^d(\br^n)$ which are homogeneous of degree $0 \le k \le d$ in $\{x_i\}$. The Killing vector fields on $\br^n$ are infinitesimal translations and rotations, and so to prove the theorem, we need to show that any element of $\cL^d_k$ is a polynomial in the elements $p_i$ and $V_{ij}=x_ip_j-x_jp_i, \; i,j=1, \dots, n$. The Hamiltonian is given by $\cH_{\br^n}=\frac12 \sum_{i=1}^{n} p_i^2$, and so $\cL^d_k$ is the space of polynomials $\cK=\cK(x,p)$ which are homogeneous in $\{p_i\}$ of degree $d$, homogeneous in $\{x_i\}$ of degree $k \le d$ and satisfy the equation $\delta \cK = 0$, where $\delta = \sum_{i=1}^{n} p_i \frac{\pd}{\pd x^i}$. For $i,j=1, \dots, n$, introduce the operators $\a_{ij}= \frac{\pd^2}{ \pd x_i \pd p_j} - \frac{\pd^2}{ \pd x_j \pd p_i}$. One easily checks that $[\delta, \a_{ij}] = 0$, and so $\a_{ij}: \cL^d_k \to \cL^{d-1}_{k-1}$. Moreover, for $\cK \in \cL^d_k$ one has $\sum_{i,j=1}^{n} V_{ij} \a_{ij} \cK = 2k(d+1) \cK$. The claim now follows by induction on $k$, since in the case $k=0$, it is trivially satisfied.
\end{proof}

To establish Theorem~\ref{t:KTconst} for the sphere $S^n$, one embeds it as the round sphere in $\br^{n+1}$ and introduces the spherical coordinates $u_0=r, u_1, \dots, u_n$ on $\br^{n+1}$, with $r$ being the distance from the origin. Given a Killing tensor field $K=K_{i_1 \dots i_d}(u_1, \dots, u_n) \in \sK^d(S^n), \; 1 \le i_s \le n$, one checks by~\eqref{eq:defK} that the tensor field $K^0= K^0_{j_1 \dots j_d}(r,u_1, \dots, u_n), \; 0 \le j_s \le n$, defined by $K^0_{j_1 \dots j_d}(r, u_1, \dots, u_n) = r^{2d} K_{j_1 \dots j_d}(u_1, \dots, u_n)$, when $j_1, \dots, j_d \ge 1$ and $K^0_{j_1 \dots j_d}(r, u_1, \dots, u_n) = 0$, otherwise, is a Killing tensor field of rank $d$ on $\br^{n+1} \setminus \{0\}$, and hence, by Fact~\ref{it:fext}, extends to a Killing tensor field on $\br^{n+1}$, which we denote by the same symbol. Applying Theorem~\ref{t:KTRn} we obtain that the function $\cK^0$ (relative to Cartesian coordinates in $\br^{n+1}$) is a polynomial in $p_i$ and $V_{ij}=x_ip_j-x_jp_i$. Moreover, by construction we have $\delta' \cK^0 = 0$, where $\delta' = \sum_{i=1}^{n+1} x_i \frac{\pd}{\pd p^i}$, and also we have $\delta \cK^0 = 0$, with $\delta = \sum_{i=1}^{n+1} p_i \frac{\pd}{\pd x^i}$. For a polynomial $f=f(x,p)$ homogeneous in $\{p_i\}$ of degree $d$ and homogeneous in $\{x_i\}$ of degree $k \le d$, we have $[\delta,\delta'] f = (d-k)f$. Hence from the fact that $([\delta,\delta'])^j \cK^0 = 0$ for $j \ge 1$ we deduce that all the components $\cK^0$ homogeneous in $\{x_i\}$ of degree smaller than $d$ must vanish. It follows that $\cK^0$ is a polynomial in $V_{ij}$ only. These functions on $\br^{n+1}$ correspond to infinitesimal rotations of $S^n$, and so the Killing tensor field $K$ is decomposable.

To prove Theorem~\ref{t:KTconst} for the hyperbolic space $H^n$, one may notice that the claim of Theorem~\ref{t:KTRn} remains true for a flat \emph{pseudo-Riemannian} space of any signature by modifying the proof accordingly, and then follow the argument in the previous paragraph for the standard embedding $H^n \subset \br^{n,1}$. Alternatively, one can apply Theorem~\ref{t:dual}.

\begin{observation} \label{o:sl2inv}
  For use in the next section, we rephrase Theorem~\ref{t:KTconst} for the (unit) sphere $S^n$ as follows. We identify the space $T\br^{n+1}$ with the space $\br^{2n+2} = \br^{n+1} \oplus \br^{n+1}$ of pairs of vectors $(X,P), \, X, P \in \br^{n+1}$. Then any Killing covector field $K$ on $S^n$ is defined as follows: $K(X)(P)=\<AX, P\>$, for $X \in S^n \subset \br^{n+1}$ and $P \in T_XS^n$, where $A \in \so(n+1)$. This gives a linear isomorphism between the space of Killing covector fields on $S^n$ and the space spanned by the polynomials $V_{ij}(X)(P) = x_ip_j-x_jp_i$, for $X, P \in \br^{n+1}$. Note that any of $V_{ij}$, and hence any polynomial in them, is invariant under the action of the group $\SL(2)$ on $\br^{2n+2}$ defined by
  \begin{equation}\label{eq:SL2action}
    A.(X,P) = (a_{11}X + a_{21}P, a_{12}X + a_{22}P), \text{ for } A=\begin{pmatrix} a_{11} & a_{12} \\ a_{21} & a_{22} \end{pmatrix} \in \SL(2).
  \end{equation}
  The converse is also true: any polynomial on $\br^{2n+2}=\{(X,P) \, | \, X, P \in \br^{n+1}\}$ which is invariant under the $\SL(2)$ action given in~\eqref{eq:SL2action} is a polynomial in the polynomials $V_{ij}$ (by the First Fundamental Theorem of Invariant Theory for $\SL(2)$~\cite[Section~11.1.2]{Pro}).

  We can therefore say that a covariant tensor field $K$ on $S^n$ of rank $d$ is Killing if and only if the corresponding function $\cK$ is the restriction to $TS^n$ of a polynomial $\Phi_K(X,P)$ on $T\br^{n+1}$ homogeneous of degree $d$ in both $X$ and $P$ and invariant under the $\SL(2)$ action given by~\eqref{eq:SL2action}.
\end{observation}

\section{Killing tensor fields on symmetric spaces of rank one (of non-constant curvature)}
\label{s:rk1}

Simply connected globally symmetric spaces of rank $1$ of non-constant curvature are the complex projective space $\bc P^m$, the complex hyperbolic space $\bc H^m$, the quaternionic projective space $\bh P^m$, the quaternionic hyperbolic space $\bh H^m$, the Cayley projective plane $\bo P^2$ and the Cayley hyperbolic plane $\bo H^2$, where for the former four spaces, we require $m \ge 2$.

By Theorem~\ref{t:dual}, the complexifications of the algebras $\sK$ for the dual spaces are isomorphic, and so we focus on the algebras $\sK(\bc P^m)$ and $\sK(\bh P^m)$ for $m \ge 2$ and $\sK(\bo P^2)$.

We note that for compact rank $1$ symmetric spaces of non-constant curvature, the Hamiltonian can be expressed in the ``closed'' form relative to geodesic normal coordinates (see Section~\ref{s:kts} for unexplained notation).

\begin{proposition} [{\cite[Corollary~1]{MN3}}] \label{p:rk1}
  Let $(M,g)$ be a compact Riemannian symmetric space of rank one of non-constant curvature, with the metric scaled in such a way that the sectional curvature lies in $[1,4]$.

  In the notation of Proposition~\ref{p:Jac}, the Hamiltonian is given by
  \begin{equation*}
     \cH(X,P) =\tfrac12 \|P\|^2 - \phi(\|X\|^2) (\|X\|^2\|P\|^2-\<X,P\>^2) + \tfrac{1}{6\cos^2 \|X\| } R(P,X,X,P),
  \end{equation*}
  for $X, P \in \m$ with $\|X\| < \pi/2$, where $\phi(\|X\|^2)= \frac{3 \cos^2\|X\|(\sin^2\|X\|-\|X\|^2)+\|X\|^2\sin^2\|X\|}{6\|X\|^2\cos^2\|X\|\sin^2\|X\|}$.
\end{proposition}
The proof follows from Proposition~\ref{p:Jac} below and the fact that the curvature tensor has the \emph{Osserman property}: for any nonzero vector $X$ at any point of $M$, the restriction of the Jacobi operator $R_X$ to the subspace $X^\perp$ has two eigenvalues, $\|X\|^2$ and $4\|X\|^2$.

At present, the decomposability question is fully understood for the complex and quaternionic projective spaces and for \emph{quadratic} Killing tensors for $\bo P^2$, as detailed in the following subsections.

\subsection{Killing tensor fields on \texorpdfstring{$\bc P^m$}{\unichar{"2102}P\textnsuperior}}
\label{ss:cpm}

There are three independent proofs of the following result in the literature.

\begin{theorem}[{\cite[Corollary~5]{East}, \cite[Theorem~2.2]{ST2}, \cite[Theorem~2]{DN}}] \label{t:cpn}
All Killing tensor fields on the complex projective space $\bc P^m, \, m \ge 2$, are decomposable.
\end{theorem}

In~\cite[Theorem~4, see also Sections~5 and~7]{East} it is shown that
\begin{equation*}
\dim \sK^d(\bc P^m) = \dim \sK^d(\bc H^m) = \sum\nolimits_{p+2q=d} C_{pq}^2- \sum\nolimits_{p+2q=d-1} C_{pq}^2,
\end{equation*}
where $C_{pq}=\frac{(m + q - 1)!(m + p + q)!(p + 1)}{q!(p + q + 1)!(m - 1)!m!}$.

We give a sketch of the proof of Theorem~\ref{t:cpn} following~\cite[Section~3]{DN}.

Denote $J$ the complex structure on $\br^{2m+2},\; m \ge 2$; for $X \in S^{2m+1}$, we denote $\xi = JX$. The group $S^1 = \{e^{tJ} \, | \, t \in \br\} \subset \SO(2m+2)$ acts on $S^{2m+1}$ by isometries, with equidistant geodesic orbits isometric to the unit circle. This defines the Hopf fibration $\pi: S^{2m+1} \to \bc P^m = S^{2m+1}/S^1$, with the projection map $\pi$ being a Riemannian submersion with geodesic fibres. The action of $S^1$ preserves both the horizontal distribution $\scH$ and the vertical distribution $\scV$.

Now for any $S^1$-invariant symmetric covariant tensor field $K$ of rank $d$ on $S^{2m+1}$, its projection $\overline{K}$, defined by $\overline{K}(\pi_*Y_1, \dots, \pi_*Y_d)=K(Y_1, \dots, Y_d)$ for horizontal vectors $Y_1, \dots, Y_d$ tangent to $S^{2m+1}$ at the same point, is a well-defined tensor field on $\bc P^m$. What is more, if $K$ is a covariant Killing tensor field on  $S^{2m+1}$, then $\overline{K}$ is a covariant Killing tensor field on $\bc P^m$. Indeed, any geodesic $\overline{\gamma}$ on $\bc P^m$ lifts to a horizontal geodesic $\gamma$ on the sphere, and as the function on $T^*S^{2m+1}$ defined by $K$ is constant along $\gamma$, so must also be the function on $T^*\bc P^m$ defined by $\overline{K}$ along $\overline{\gamma}$.

We first prove that this correspondence is surjective:

\begin{proposition} \label{p:liftC}
    For any covariant Killing tensor field $L$ on $\bc P^m$, there exists an $S^1$-invariant, covariant Killing tensor field $K$ on $S^{2m+1}$ such that $\overline{K}=L$.
\end{proposition}

Such a tensor field $K$ is not, in general, unique, but this causes no issues. The important point is that under the mapping $K \mapsto \Phi_K$ given in Observation~\ref{o:sl2inv}, the space of Killing, $S^1$-invariant tensor fields $K$ on $S^{2m+1}$ is linearly isomorphic to the space of polynomials in $\br^{4m+4} = \{(X,P) \, | \, X, P \in \br^{2m+2}\}$, which are invariant under the action of the group $\SL(2)$ given in~\eqref{eq:SL2action} and are invariant under the action of the group $S^1$ given by $t.(X,P) = (e^{tJ}X, e^{tJ}P), \, t \in \br$, and are homogeneous in $X$ and in $P$, of the same degree. When that degree is $1$, we obtain the space $\cL$ of polynomials coming from $S^1$-invariant Killing covector fields: any such covector field corresponds under $\Phi$ to the polynomial
  \begin{equation}\label{eq:cvf}
  T_A= \<AX, P\>, \qquad  A \in \ug(m+1),
  \end{equation}
where $\ug(m+1)$ is the centraliser of $J$ in $\so(2m+2)$.

Now the proof of Theorem~\ref{t:cpn} is completed by the following proposition:
  \begin{proposition} \label{p:polyC}
    The algebra of polynomials on $\br^{4m+4} = \{(X,P) \, | \, X, P \in \br^{2m+2}\}$ which are invariant under the simultaneous actions of the group $\SL(2)$ given in~\eqref{eq:SL2action} and the group $S^1$ given by $t.(X,P) = (e^{tJ}X, e^{tJ}P)$ is generated by the polynomials $T_A \in \cL$ given by~\eqref{eq:cvf}.
  \end{proposition}
\begin{proof}[Sketch of the proof of Proposition~\ref{p:polyC}]
  The actions of the groups $\SL(2)$ and $S^1$ on $\br^{4m+4}$ commute. Complexifying both the space and the groups we obtain the action of the group $(\SL(2,\bc) \times \bc^*)/\Z_2 \cong \GL(2,\bc)$ on $\bc^{4m+4}$ (where $\Z_2 = \{\pm(I_2,1)\}$ is the ineffective kernel of the action). The $\GL(2,\bc)$-module $\bc^{4m+4}$ splits into the direct sum of $m+1$ standard $2$-dimensional $\GL(2,\bc)$-submodules (vectors) and $m+1$ dual $2$-dimensional $\GL(2,\bc)$-submodules (covectors). By the First Fundamental Theorem of Invariant Theory~\cite[Theorem~9.1.4]{Pro}, the algebra of invariant polynomials of this action of $\GL(2,\bc)$ on $\bc^{4m+4}$ is generated by all the pairings of the vectors with the covectors. An easy computation shows that the complex span of these generators coincides with the complexification of the space $\cL$ of polynomials $T_A, \, A \in \ug(m+1)$. The claim follows from the fact that for real $X$ and $P$, the polynomials $T_A$ are also real.
\end{proof}

\begin{proof}[Sketch of the proof of Proposition~\ref{p:liftC}]
For $d \ge 0$, denote $\ocS^d$ the space of smooth, symmetric, covariant tensor fields of rank $d$ on $\bc P^m$, and denote $\cS^d$ the space of smooth, symmetric, $S^1$-invariant, covariant tensor fields of rank $d$ on $S^{2m+1}$.

Let $\omega$ be the $1$-form dual to the vector field $\xi$. A tensor field $K \in \cS^d$ has the decomposition
\begin{equation}\label{eq:Jinv}
  K = \pi^*L_d + \pi^*L_{d-1} \odot \omega + \pi^*L_{d-2} \odot \omega^{\odot 2} + \dots + \pi^*L_1 \odot \omega^{\odot (d-1)} + \pi^*L_0 \omega^{\odot d},
\end{equation}
for tensor fields $L_k \in \ocS^k,\, k = 0, \dots, d$. Note that $\overline{K} = L_d$.

Define the following operators:
\begin{equation}\label{eq:def4opC}
\begin{alignedat}{3}
  \od: \, & \ocS^k \to \ocS^{k+1} & &\qquad\qquad& (\od T)(Y^{k+1})& = (k+1) (\on_Y T)(Y^k),\\
  \oi: \, & \ocS^k \to \ocS^{k-1} & &\qquad\qquad& (\oi T)(Y^{k-1})& = \sum\nolimits_{i=1}^{2m} (\on_{e_i} T)(Y^{k-1},J e_i), \\
  \orJ: \, & \ocS^k \to \ocS^k & &\qquad\qquad& (\orJ T)(Y^k)& = k \, T (Y^{k-1},J Y), \\
  \ot: \, & \ocS^k \to \ocS^{k-2} & &\qquad\qquad& (\ot T)(Y^{k-2})& = \sum\nolimits_{i=1}^{2m} T (Y^{k-2},e_i, e_i), \\
\end{alignedat}
\end{equation}
where $Y$ is a vector field on $\bc P^m$, $\{e_i\}$ is a (local) orthonormal frame on $\bc P^m$, and where we denote $Y^k$ the $k$-tuple consisting of $k$ copies of $Y$. We define $\ocS^k = 0$ when $k < 0$.

From tensorial calculations and O'Neill formulas for the Hopf submersion $\pi: S^{2m+1} \to \bc P^m$ we prove the following:
\begin{lemma} \label{l:deltaJandbrackets}
\leavevmode
  \begin{enumerate}[label=\emph{(\alph*)},ref=\alph*]
    \item \label{it:deltaJ}
    A tensor field $K \in \cS^d$ given by~\eqref{eq:Jinv} is Killing on $S^{2m+1}$ if and only if on $\bc P^m$, the following equations are satisfied:
    \begin{equation}\label{eq:deltaJ}
         \od \; L_d = 0 \qquad \text{and} \qquad \od \; L_{k-1} = 2k \orJ \; L_k, \quad k = d, \dots, 1.
    \end{equation}

    \item \label{l:bracketsC}
      In the notation of~\eqref{eq:def4opC}, the following holds:
        \begin{equation}\label{eq:bracketsC}
            [\od, \oi] = -4(m+k) \orJ, \qquad  [\od, \ot] = 2 [\oi, \orJ], \qquad [\ot, \orJ] = 0,
        \end{equation}
      where in the first equation, both sides act on the elements from $\ocS^k$.
  \end{enumerate}
\end{lemma}

The first equation of~\eqref{eq:deltaJ} says that the tensor field $L_d \in \ocS^d$ is Killing on $\bc P^m$. Hence to prove Proposition~\ref{p:liftC} we need to construct, starting with an arbitrary Killing tensor field $L_d \in \ocS^d$, tensor fields $L_{k-1} \in \ocS^{k-1}, \, k = d, \dots, 1$, such that the remaining equations of~\eqref{eq:deltaJ} are satisfied. We claim that for a given Killing tensor field $L_d \in \ocS^d$, the tensor fields $L_{d-1}, L_{d-2},$ $\dots, L_1, L_0$ consecutively defined by
\begin{equation}\label{eq:defLk}
\begin{gathered}
  L_{d-1} = C_d \, \oi \, L_d, \qquad L_{k-1} = C_k (\oi \, L_{k} - (k+1) \ot \, L_{k+1}), \quad k = d-1, d-2, \dots, 1, \\
  \text{where} \; C_k = -k((2m+d+k)(d-k+1))^{-1},
\end{gathered}
\end{equation}
satisfy equations~\eqref{eq:deltaJ}.

For example, according to~\eqref{eq:defLk} we have $\od \, L_{d-1} = C_d \, \od \, \oi L_d = C_d \, ([\od, \oi] + \oi \, \od) L_d = -4 C_d (m+d) \orJ \, L_d = 2d \, \orJ \, L_d$, as required by~\eqref{eq:deltaJ}, where in the second last equation we used the formula for $[\od, \oi]$ given in~\eqref{eq:bracketsC} and the fact that $\od \, L_d = 0$, and in the last one, the expression for $C_d$ given in~\eqref{eq:defLk}. One verifies the remaining equations of~\eqref{eq:deltaJ} by induction on $k=d-1, \dots, 1$ using formulas~\eqref{eq:defLk} and the commutators~\eqref{eq:bracketsC}. Thus given a covariant Killing tensor field $L_d$ on $\bc P^m$, we construct the tensor fields $L_{d-1}, L_{d-2}, \dots, L_1, L_0$ on $\bc P^m$ by~\eqref{eq:defLk}, pull them back to tensor fields $\pi^*L_k$ on $S^{2m+1}$ and then compose a symmetric, covariant tensor field $K$ on $S^{2m+1}$ by~\eqref{eq:Jinv}. The tensor field $K$ is Killing and $S^1$-invariant, and $\overline{K}=L_d$, as required. This completes the proof of Proposition~\ref{p:liftC}.
\end{proof}

\subsection{Killing tensor fields on \texorpdfstring{$\bh P^m$}{\unichar{"210D}P\textnsuperior}}
\label{ss:hpm}

In sharp contrast with all the previous cases, quaternionic projective spaces $\bh P^m, \, m \ge 3$, admit \emph{indecomposable} Killing tensor fields, already of rank $2$.

\begin{theorem}[{\cite[Theorem~1]{MN1}}] \label{t:hpninde}
  The space $\sK^2(\bh P^m), \, m \ge 3$, contains an irreducible $\Sp(m+1)$-module $\sQ$ of dimension $\frac16(m - 2)(m + 1)(2m + 1)(2m + 3)$ all of whose nonzero elements are indecomposable.
\end{theorem}
An explicit construction is given below; see formula~\eqref{eq:hTS}. In~\cite[Theorem~4]{MN3} it was shown that any \emph{quadratic} Killing tensor field on $\bh P^m, \, m \ge 3$, is the sum of a decomposable one and of an element of $\sQ$, while any quadratic Killing tensor field on $\bh P^2$ is decomposable.

The following theorem describes Killing tensor fields of an arbitrary rank:
\begin{theorem} [{\cite[Theorem~1]{DN}}] \label{t:hpn}
The algebra $\sK(\bh P^m)$ of (covariant) Killing tensor fields on the quaternionic projective space $\bh P^m, \, m \ge 3$, is generated by Killing covector fields and the quadratic Killing tensor fields from $\sQ$. All Killing tensor fields on $\bh P^m, \, m \le 2$, are decomposable.
\end{theorem}

We sketch the proof of Theorem~\ref{t:hpn} following~\cite[Section~4]{DN}. The general concept of the proof is similar to that for $\bc P^m$.

Denote $J_1,J_2,J_3$ orthogonal complex structures on $\br^{4m+4},\; m \ge 1$, such that $J_1J_2=J_3$, and denote $\xi_\alpha = J_\alpha X,\, \alpha=1,2,3, \, X \in S^{4m+3}$, the orthonormal vector fields on the unit sphere $S^{4m+3} \subset \br^{4m+4}$. The group $\Sp(1) \subset \SO(4m+4)$ with the Lie algebra $\spg(1) = \Span(J_1,J_2,J_3)$ acts on $S^{4m+3}$ by isometries, with totally geodesic orbits isometric to the unit sphere $S^3$. This defines the Hopf fibration $\pi: S^{4m+3} \to \bh P^m$, with the projection map $\pi$ being a Riemannian submersion with totally geodesic fibres. We denote $\scH$ and $\scV$ the horizontal and the vertical distributions, respectively. The action of $\Sp(1)$ preserves both distributions $\scH$ and $\scV$. For a vertical vector field $\xi$ and a horizontal vector field $Y$ we denote $J_\xi Y = \sum_{\alpha=1}^{3} \<\xi,\xi_\alpha\> J_\alpha Y$.

By the argument similar to that in the proof for $\bc P^m$, for any $\Sp(1)$-invariant symmetric covariant Killing tensor field $K$ on $S^{4m+3}$, its projection $\overline{K}$, defined using horizontal vectors as in Subsection~\ref{ss:cpm}, is a well-defined Killing tensor field on $\bh P^m$. We first prove that this projection is surjective (although, in general, it is not injective):

\begin{proposition} \label{p:liftH}
    For any Killing tensor field $L$ on $\bh P^m$, there exists a Killing, $\Sp(1)$-invariant tensor field $K$ on $S^{4m+3}$ such that $\overline{K}=L$.
\end{proposition}

Now we consider Killing, $\Sp(1)$-invariant tensor fields $K$ on $S^{4m+3}$. Under the map $K \mapsto \Phi_K$ given in Observation~\ref{o:sl2inv}, they are in one-to-one correspondence with the polynomials on $\br^{8m+8} = \{(X,P) \, | \, X, P \in \br^{4m+4}\}$, which are invariant under the action of the group $\SL(2)$ given in~\eqref{eq:SL2action} and are invariant under the action of the group $\Sp(1)$ given by $U.(X,P) = (UX, UP)$, for $U\in \Sp(1)$ (and are homogeneous in $X$ and in $P$, of the same degree).

One family of such polynomials is the space $\cL$ of polynomials coming from the $\Sp(1)$-invariant Killing covector fields: any such covector field corresponds under $\Phi$ to the polynomial
  \begin{equation}\label{eq:hvf}
  T_A= \<AX, P\>, \qquad  A \in \spg(m+1),
  \end{equation}
  where $\spg(m+1)$ is the centraliser of $\spg(1)$ in $\so(4m+4)$.

Another family $\cQ$ has been constructed in~\cite[Section~2]{MN1}. Denote $V_{m+1}$ the space of symmetric operators on $\br^{4m+4}$ which commute with $\spg(1)$. For $S_1, S_2 \in V_{m+1}$, we define the polynomial $T_{S_1,S_2}$ on $\br^{8m+8}$ by
  \begin{equation} \label{eq:hTS}
    T_{S_1,S_2}(X,P)=\sum\nolimits_{\a=1}^{3} \<S_1J_\a X, P\>\<S_2J_\a X, P\>,
  \end{equation}
for $X,P \in \br^{4m+4}$. We denote $\cQ=\Span(T_{S_1,S_2} \, | \, S_1,S_2 \in V_{m+1})$. When $m \ge 3$, the space of the projections to $\bh P^m$ of the elements of $\cQ$ contains an irreducible $\Sp(m+1)$-module $\sQ$ of dimension $\frac16(m - 2)(m + 1)(2m + 1)(2m + 3)$ all of whose nonzero elements are indecomposable. To see this, we note that the irreducible decomposition of the $\Sp(m+1)$-module $V_{m+1}$ is given by $V_{m+1} = R(\pi_2) +1$ (in the notation of \cite{VO}, where $1$ is the $1$-dimensional trivial module). As $T_{S_1,S_2}$ is bilinear and symmetric in $S_1, S_2$, the $\Sp(m+1)$-module $\cQ$ is the image of $\Sym^2(V_{m+1})$, which contains the submodule $\Sym^2(R(\pi_2)) = R(\pi_4) + R(2\pi_2)+R(\pi_2)+1$ for $m \ge 3$; the summand $R(\pi_4)$ occurs in $\Sym^2(V_{m+1})$ with multiplicity one. On the other hand, the adjoint representation $\Ad$ of $\Sp(m+1)$ is isomorphic to $R(2\pi_1)$, and so the space of decomposable quadratic Killing tensor fields on $\bh P^m$, being the image of $\Sym^2(\Ad)= R(4\pi_1) + R(2\pi_2) + R(\pi_2) + 1$, contains no submodule isomorphic to $R(\pi_4)$. By~\cite[Section~2]{MN1}, the image $\sQ$ of the summand $R(\pi_4)$ under the map $S_1 \odot S_2 \mapsto T_{S_1,S_2}$ followed by the projection to $\bh P^m$ is nonzero. Hence $\sQ$ is isomorphic to $R(\pi_4)$ and meets the space of decomposable quadratic Killing tensor fields trivially.

The proof of Theorem~\ref{t:hpn} is completed by the following proposition:
  \begin{proposition} \label{p:polyH}
    The algebra of polynomials on $\br^{8m+8} = \{(X,P) \, | \, X, P \in \br^{4m+4}\}$ which are invariant under the simultaneous actions of the group $\SL(2)$ given in~\eqref{eq:SL2action} and the group $\Sp(1)$ given by $U.(X,P) = (UX, UP)$ is generated by the polynomials $T_A \in \cL$ given by~\eqref{eq:hvf} and the polynomials $T_{S_1,S_2} \in \cQ$ given by~\eqref{eq:hTS}.
  \end{proposition}
For $m=2$, this proposition is also true, but in that case, the projections to $\bh P^2$ of the elements of $\cQ$ are decomposable, and hence all the elements of $\sK(\bh P^2)$ are decomposable. More precisely, for every $S \in V_3$ in diagonal form (to which every element of $V_3$ can be brought by the action of $\Sp(3)$), \cite[Proof of Theorem~4(a)]{MN3} gives an identity of polynomials on $\br^{24}$ expressing $T_{S,S}$ as the sum of a quadratic form in the polynomials $T_A, \, A \in \spg(3)$, and of an element of $\cQ$ whose projection to $\bh P^2$ is zero.

\begin{proof}[Sketch of the proof of Proposition~\ref{p:polyH}]
  The actions of the groups $\SL(2)$ and $\Sp(1)$ on $\br^{8m+8}$ commute. Complexifying both the space and the groups we obtain the action of the group $(\SL(2,\bc) \times \Sp(1,\bc))/\Z_2 \cong \SO(4,\bc)$ on $\bc^{8m+8}$. The $\SO(4,\bc)$-module $\bc^{8m+8}$ splits into the direct sum of $2m+2$ standard $4$-dimensional $\SO(4,\bc)$-submodules $\bc^4$; one may think of this action as of multiplication from the left of a $4 \times (2m+2)$ complex matrix $Z$ by a matrix from $\SO(4, \bc)$. By the First Fundamental Theorem of Invariant Theory~\cite[Theorem~11.2.1]{Pro}, the algebra of invariant polynomials of this action is generated by the inner products of the pairs of columns of $Z$ and by the $4 \times 4$ determinants formed by the quadruples of columns of $Z$. One readily verifies that the complex span of the inner products coincides with the complexification of the space $\cL$ of polynomials $T_A$ given by~\eqref{eq:hvf}, while the complex span of the $4 \times 4$ determinants, modulo quadratic forms in the inner products of columns, coincides with the complexification of the space $\cQ$ of polynomials $T_{S_1,S_2}$ given by~\eqref{eq:hTS}. The fact that for real $X$ and $P$, the polynomials $T_A$ and $T_{S_1,S_2}$ are also real completes the proof.
\end{proof}

\begin{proof}[Sketch of the proof of Proposition~\ref{p:liftH}]
The idea of the proof is somewhat similar to that of Proposition~\ref{p:liftC}. However, as the vertical distribution $\scV$ is no longer $1$-dimensional, we work on the sphere $S^{4m+3}$ rather than on the space $\bh P^m$, and the proof is much more technically involved. We start with a rank $d$ Killing tensor field $L$ on $\bh P^m$ and take the pullback $L_d=\pi^*L$ on $S^{4m+3}$, an $\Sp(1)$-invariant section of the bundle $\Sym^d(\scH^*)$. The tensor field $L_d$ is in general not Killing on $S^{4m+3}$. To make it into a Killing tensor field which descends to the given Killing tensor field on $\bh P^m$, we consecutively add to $L_d$ tensor fields $L_{d-k}$ which are sections of the bundles $\Sym^k(\scV^*) \otimes \Sym^{d-k}(\scH^*)$ for $k=1, \dots, d$. These tensor fields must satisfy certain differential equations which we solve explicitly.

For $a, b \ge 0$, we define $\cS^{a,b}$ to be the space of symmetric, $\Sp(1)$-invariant, covariant tensor fields on $S^{4m+3}$ of rank $a+b$ such that $L(\xi^{k}, Y^l) = 0$ for any $L \in \cS^{a,b}$ and any vertical vector field $\xi$ and horizontal vector field $Y$, unless $k=a$ and $l = b$.

We define the following five operators:
\begin{equation}\label{eq:def4opH}
\begin{alignedat}{3}
  \delta: \, & \cS^{a,b} \to \cS^{a,b+1} & &\qquad\qquad& (\delta T)(\xi^a, Y^{b+1})& = (b+1) (\nabla_Y T)(\xi^a, Y^b),\\
  \iota: \, & \cS^{a,b} \to \cS^{a+1,b-1} & &\qquad\qquad& (\iota T)(\xi^{a+1}, Y^{b-1})& = \sum\nolimits_{i=1}^{4m} (\nabla_{e_i} T)(\xi^a, Y^{b-1},J_\xi e_i), \\
  \rJ: \, & \cS^{a,b} \to \cS^{a+1,b} & &\qquad\qquad& (\rJ T)(\xi^{a+1}, Y^b)& = b \, T (\xi^a, Y^{b-1},J_\xi Y), \\
  \tau: \, & \cS^{a,b} \to \cS^{a,b-2} & &\qquad\qquad& (\tau T)(\xi^a, Y^{b-2})& = \sum\nolimits_{i=1}^{4m} T (\xi^a, Y^{b-2},e_i, e_i), \\
  \nu: \, &  \cS^{a,b} \to \cS^{a,b} & &\qquad\qquad& (\nu T)(\xi^a, Y^b)& = \tbinom{a}{2} \|\xi\|^2\sum\nolimits_{\a=1}^{3} T (\xi_\a, \xi_\a,\xi^{a-2}, Y^b), \\
\end{alignedat}
\end{equation}
for $T \in \cS^{a,b}$, where $\{e_i\}$ is an orthonormal horizontal frame, $\{\xi_\a\}$ is an orthonormal vertical frame, and $\xi$ and $Y$ are vertical and horizontal vector fields, respectively (and where we define $\cS^{a,b} = 0$ when $b < 0$).

Suppose $K$ is a symmetric, covariant, $\Sp(1)$-invariant tensor field of rank $d$ on $S^{4m+3}$. We have the following decomposition:
\begin{equation}\label{eq:KLH}
  K=L_0 + L_1 + \dots + L_{d-1} + L_d, \quad \text{where  } L_{d-k} \in \cS^{k,d-k}.
\end{equation}

The following lemma is proved by standard, but quite lengthy, tensorial calculations and O'Neill formulas for the Hopf submersion $\pi: S^{4m+3} \to \bh P^m$.
\begin{lemma} \label{l:KillingHbracketsH}
\leavevmode
\begin{enumerate}[label=\emph{(\alph*)},ref=\alph*]
  \item  \label{it:KillingH}
    A symmetric, covariant, $\Sp(1)$-invariant tensor field $K$ given by~\eqref{eq:KLH} is Killing on $S^{4m+3}$ if and only if the following equations are satisfied:
  \begin{equation}\label{eq:KillingH}
    \delta L_{d-k} = 2k \, \rJ L_{d-k+1}, \qquad \text{for all  } k = 0, 1, \dots, d.
  \end{equation}

  \item \label{it:bracketsH}
  The operators~\eqref{eq:def4opH} satisfy the following commutation relations: for $T \in \cS^{a,b}$,
  \begin{gather}
    2 ([\iota, \rJ] \, T)(\xi^{a+2}, Y^{b-1}) = \|\xi\|^2 ([\delta, \tau] \, T)(\xi^a, Y^{b-1}), \label{eq:iJH} \\
    ([\nu, \rJ] \, T)(\xi^{a+1}, Y^{b}) = a b \|\xi\|^2 \sum\nolimits_{\a=1}^{3} T(\xi^{a-1}, \xi_\a, Y^{b-1},J_\a Y), \label{eq:nuJH} \\
    [\tau, \rJ] = [\delta, \nu] = [\tau, \nu] = 0, \label{eq:tJH} \\
    [\delta, \iota] \, T =  (c(a,b) \rJ  - 4 [\nu, \rJ]) T, \quad \text{where} \quad c(a,b) = -4(2m+b-a-1), \label{eq:diH}
  \end{gather}
  and where $\xi$ and $Y$ are vertical and horizontal vector fields, respectively.
\end{enumerate}
\end{lemma}

Suppose we are given a Killing tensor field $L$ of rank $d$ on $\bh P^m$. We pull it back to a tensor field $L_d =\pi^*L \in \cS^{0,d}$. Note that $\delta L_d = 0$, which is the first equation of~\eqref{eq:KillingH}. To prove Proposition~\ref{p:liftH}, we need to construct tensor fields $L_{d-1} \in \cS^{1,d-1}, \, L_{d-2} \in \cS^{2,d-2}, \ldots, L_{1} \in \cS^{d-1,1}$ and $L_0 \in \cS^{d,0}$ such that the remaining $d$ equations of~\eqref{eq:KillingH} are also satisfied, and then the tensor field $K$ given by~\eqref{eq:KLH} will be a Killing $\Sp(1)$-invariant tensor field which descends to $L$, as required.

The proof of Proposition~\ref{p:liftH} is completed by the following lemma.
\begin{lemma} \label{l:lifts}
  The following hold:
  \begin{enumerate}[label=\emph{(\alph*)},ref=\alph*]
    \item \label{it:nuinv}
    For any $a > 0$ and $b \ge 0$, the operator $-\frac{2}{a}(\nu + a(2m+b)\, \id)$ on the space $\cS^{a,b}$ is invertible.

    \item \label{it:Ld-m}
    Given a tensor field $L_d \in \cS^{0,d}$ with $\delta L_d = 0$, the tensor fields $L_{d-k} \in \cS^{k,d-k}$, $k = 1, \dots, d$, consecutively defined as below satisfy equations~\eqref{eq:KillingH}:
    \begin{align}
        L_{d-1} & = - (2(2m+d-1))^{-1} \iota L_d, \label{eq:Ld-1} \\
        -\tfrac{2}{k}(\nu + k(2m+d-k))L_{d-k} & = \iota L_{d-k+1} - (k-1)\|\xi\|^2 \tau L_{d-k+2}, \; \; k =1,\dots,d \label{eq:Ld-m}.
    \end{align}
  \end{enumerate}
\end{lemma}
Here assertion~\eqref{it:nuinv}, with $a=k$ and $b=d-k$, is needed for the tensor field $L_{d-k}$ in~\eqref{eq:Ld-m} to be well defined. To prove it, let $T \in \cS^{a,b}$, fix a point of $S^{4m+3}$ and a horizontal vector $Y$ at that point, and consider the homogeneous polynomial $f(\xi)=T(\xi^a,Y^b)$ of degree $a$ on the $3$-dimensional vertical space. By~\eqref{eq:def4opH}, we have $(\nu T)(\xi^a,Y^b)=\frac12\|\xi\|^2(\Delta f)(\xi)$, where $\Delta$ is the Laplacian on the vertical space. Writing $f=\sum_{0 \le j \le a/2} \|\xi\|^{2j}h_{a-2j}$, where $h_{a-2j}$ is a harmonic polynomial of degree $a-2j$, we obtain $\frac12\|\xi\|^2\Delta(\|\xi\|^{2j}h_{a-2j})=j(2a-2j+1)\|\xi\|^{2j}h_{a-2j}$. As the components of this decomposition are obtained from $T$ by $\Sp(1)$-equivariant linear bundle maps, the operator $\nu$ is diagonalisable on $\cS^{a,b}$, with nonnegative eigenvalues $j(2a-2j+1)$, and so the operator $\nu + a(2m+b)\, \id$ is invertible when $a>0$.

The proof of assertion~\eqref{it:Ld-m} is a verification by induction on $k=1, \dots, d$ of the fact that the tensor fields $L_{d-k}$ defined by~\eqref{eq:Ld-1} and~\eqref{eq:Ld-m} indeed satisfy conditions~\eqref{eq:KillingH} using the commutators given in Lemma~\ref{l:KillingHbracketsH}\eqref{it:bracketsH}. For example, to check equation~\eqref{eq:Ld-1} we note that $[\nu, \rJ] L_d = 0$ by~\eqref{eq:nuJH} and $\delta L_d = 0$ by assumption. Then from~\eqref{eq:diH} we find $\delta \iota L_d = ([\delta,\iota] + \iota \delta ) L_d = - 4(2m+d-1) \rJ L_d$, and so $L_{d-1}$ defined by~\eqref{eq:Ld-1} satisfies the equation $\delta L_{d-1} = 2 \rJ L_d$, as required.
\end{proof}

\begin{remark} \label{r:dimsk2hpn}
To the best of our knowledge, the dimensions of the spaces $\sK^d(\bh P^m)$ are only known for $d \le 2$. Clearly, $\dim\sK^1(\bh P^m) = \dim \Sp(m+1) = (m+1)(2m+3)$. By~\cite[\S4.3 and Corollary~3]{EL}, for $m \ge 2$ we obtain $\dim\sK^2(\bh P^m) = \frac12 \dim \Sp(m+1) (\dim \Sp(m+1) +1) + \dim \sQ = \frac13 (m+1)(2m+3)(4m^2+6m+5)$.
\end{remark}

\subsection{Killing tensor fields on \texorpdfstring{$\bo P^2$}{\unichar{"1D546}P\unichar{"00B2}}}
\label{ss:op2}

The Cayley projective plane admits indecomposable quadratic Killing tensors. We have the following.
\begin{theorem}[{\cite[Theorem~2]{MN1}, \cite[Theorem~4(c)]{MN3}}] \label{t:op2}
  The space $\sK^2(\bo P^2)$ is spanned by decomposable quadratic Killing tensor fields and an irreducible $\Ff$-module $\sO$ of dimension $26$ all of whose nonzero elements are indecomposable.
\end{theorem}

In view of Theorem~\ref{t:KTconst}, Theorem~\ref{t:cpn} and Theorem~\ref{t:hpn}, the classification of Killing tensor fields on rank $1$ symmetric spaces will be completed by classifying them on $\bo P^2$. We ask the following:
\begin{question} \label{q:op2}
  Is it true that the whole algebra $\sK(\bo P^2)$ is generated by the Killing vector fields and the elements of the module $\sO$?
\end{question}

Below we give an explicit construction of the $\Ff$-submodule $\sO \subset \sK(\bo P^2)$ following~\cite[Section~3]{MN1}; a representation-theoretic construction is given in~\cite[\S4.7]{EL}. The fact that $\sK^2(\bo P^2)$ is spanned by the decomposable quadratic Killing tensor fields and by $\sO$ also follows from~\cite[\S4.7]{EL}; alternatively, one can prove it using Theorem~\ref{t:quadratic}: by a combinatorial count \cite[Proof of Theorem~4(c)]{MN3}, one needs to verify that the system of linear equations~\eqref{eq:quadratic21}, \eqref{eq:quadratic22} for $\bo P^2$, in the $5440$ unknown components of a tensor satisfying~\eqref{eq:quadraticsigma}, has a solution space of dimension $676$, which can easily be done by a computer-aided calculation.

Let $H_3(\bo)$ be the Albert algebra, the Jordan algebra of $3 \times 3$ Hermitian octonion matrices. Elements of $H_3(\bo)$ have the form
  \begin{equation} \label{eq:H3O}
    A = \left(
        \begin{array}{ccc}
          r_1 & x_3^* & x_2^* \\
          x_3 & r_2 & x_1 \\
          x_2 & x_1^* & r_3 \\
        \end{array}
      \right), \qquad x_1, x_2,x_3 \in \bo, \; r_1,r_2,r_3 \in \br,
  \end{equation}
with the Jordan multiplication given by $A \circ B = \frac12(AB+BA)$. The automorphism group of $H_3(\bo)$ is the exceptional Lie group $\Ff$. Its action preserves the trace given by $\Tr(A)=r_1+r_2+r_3$, the squared norm given by $\|A\|^2=\Tr(A^2)$, and the determinant given by $\det(A)=r_1r_2r_3 + 2\Re(x_1x_2x_3^*) - r_1 \|x_1\|^2 - r_2 \|x_2\|^2 - r_3\|x_3\|^2$ (the real part of a product of three octonions does not depend on the placement of brackets). The squared norm and the determinant define an inner product $\ip$ and a symmetric trilinear form $\Phi$ on $H_3(\bo)$, respectively.

The Cayley projective plane $\bo P^2 = \Ff/\Spin(9)$ is the submanifold of $H_3(\bo)$, with the induced metric, defined as follows:
  \begin{equation*}
    \bo P^2 = \{X \in H_3(\bo) \, | \, \Tr(X)=1,\, \Phi(A,X,X)=0, \; \text{for all } A \in H_3(\bo)\}.
  \end{equation*}
The group $\Ff$ acts transitively on $\bo P^2$, and so $\bo P^2$ is the orbit of the element $E \in H_3(\bo)$ having $1$ in the $(1,1)$-entry and zero elsewhere. Denote $V$ the hyperplane $\Tr A= 0$ in $H_3(\bo)$, and for $A \in V$, define the quadratic tensor field $K_A$ on $\bo P^2$ as follows: for $X \in \bo P^2$ and $Y,Z \in T_X \bo P^2$, set $K_A(Y,Z)=\Phi(Y,Z,A)$.

To see that the quadratic tensor fields $K_A$ on $\bo P^2$ are Killing one needs to show that every $K_A$ takes constant values along any geodesic. The group $\Ff$ acts transitively on the unit tangent bundle of $\bo P^2$, and so any geodesic can be obtained, up to an affine change of parameter, by the action of an element of $\Ff$ from the geodesic
  \begin{equation*}
        \gamma(s)=\left(
        \begin{array}{ccc}
          (\cos^2 s)1 & (\cos s \sin s)1 & 0 \\
          (\cos s \sin s)1 & (\sin^2 s)1 & 0 \\
          0 & 0 & 0 \\
        \end{array}
      \right),
  \end{equation*}
where $s \in \br$ is an affine parameter, and a simple calculation shows that $K_A(\dot{\gamma}(s),\dot{\gamma}(s))=-\frac13 r_3$ in the notation of~\eqref{eq:H3O}.

Furthermore, one easily checks that $K_A$ is not identically zero for at least one $A \in V$, and since $V$ is an irreducible $26$-dimensional $\Ff$-module, the map from $V$ to $\sK^2(\bo P^2)$ defined by $A \mapsto K_A$ is a monomorphism of $\Ff$-modules. We denote $\sO$ its image.

All nonzero elements of $\sO$ are indecomposable, as by~\cite[Corollary~3]{EL}, the $\Ff$-submodule of decomposable quadratic Killing tensor fields is isomorphic to $\Sym^2(\Ad)$, which is the sum of three irreducible $\Ff$-modules, of dimensions $1053$, $324$ and $1$, while $\sO$ is irreducible of dimension $26$. In particular, $\dim \sK^2(\bo P^2) = \frac12 \cdot 52 (52+1) + 26 = 1404$.

\section{Killing tensor fields on symmetric spaces in normal coordinates}
\label{s:kts}

One of the main technical tools of the study of Killing tensor fields on symmetric spaces of higher rank is the Taylor decomposition in geodesic normal coordinates.

Local geometry of a locally symmetric space (and global geometry of a complete simply connected globally symmetric space) is fully encoded in its curvature tensor $R$ at a single point. We will see how exactly the curvature tensor determines Killing tensor fields. In particular, for \emph{quadratic} Killing tensor fields, we will obtain an explicit system of linear equations whose coefficients depend on the curvature tensor.

\subsection{The formulas and the bi-gradation}
\label{ss:formulas}

Let $(M^n,g)$ be a Riemannian symmetric space. We take $o \in M$ to be the projection of the identity in the presentation $M=G/H$ as in Subsection~\ref{ss:symsp}, and denote $\m = T_oM$. For $X \in \m$, we denote $R_X$ the Jacobi operator on $\m$ acting by $R_XY = R(Y,X)X$. We introduce geodesic normal coordinates $(x^1, \dots, x^n)$ centred at $o$, relative to an orthonormal basis of $T_oM$, and defined on a neighbourhood $U$ of $o$, and denote $(p_1, \dots, p_n)$ the corresponding coordinates on the fibres of the cotangent bundle of $M$. Under the pullback of the map $\exp_o:T_oM \to M$, this gives us the coordinates on the fibres of $T^*T_oM$. To an element of this bundle we associate a pair of vectors $(X, P) \in T_oM \oplus T_oM$, where $X= (x^1, \dots, x^n)$ and $P=(p^1, \dots, p^n)$, where $p^i = p_i$, so that $P$ is the vector dual to the corresponding element of $T_X^*T_oM$ relative to the inner product $\ip$ on $T_oM$.

\begin{proposition}[{\cite[Proposition~1]{MN3}}] \label{p:Jac}
  Let $(M,g)$ be a locally symmetric space. In the above notation, the following hold:
  \begin{enumerate}[label=\emph{(\alph*)},ref=\alph*]
    \item \label{it:JacgH}
    The metric tensor and the Hamiltonian are given, respectively, by
    \begin{align}
     \begin{split} \label{eq:symnormal}
        g(X) & = (t^{-1}\sin^2 \sqrt{t})|_{t=R_X} \\ 
            & = \sum_{m=0}^{\infty} \frac{2^{2m+1}(-1)^m}{(2m+2)!}R_X^m=\id - \frac13 R_X + \frac{2}{45}R_X^2 + O(\|X\|^6).
     \end{split}
     \\
     \begin{split} \label{eq:Hsym}
     \cH(X,P) & = \Big\< \frac{t}{2\sin^2(\sqrt{t})}\Big|_{t=R_X} P, P\Big\>  = \sum_{m=0}^{\infty} c_m \<R_X^m P,P\> \\
       & = \frac12 \|P\|^2 + \frac16 R(P,X,X,P)+\frac{1}{30}\<R_X^2 P,P\>+ O(\|X\|^6),
     \end{split}
    \end{align}
    for $X, P \in \m$, with $X$ in the domain of the geodesic normal coordinates (and, for the series, close enough to $0$), where for $m \ge 0$,
    \begin{equation}\label{eq:cm}
      c_m = \frac{(-1)^{m+1}(2m-1)2^{2m-1}B_{2m}}{(2m)!},
    \end{equation}
    where $B_{2m}$ is the $(2m)$-th Bernoulli number.

    \item \label{it:JacV}
    For the space $\sK^{1}$ of Killing vector fields we have a decomposition $\sK^{1} = \sK^{0,1} \oplus \sK^{1,1}$ (relative to the bi-gradation defined below), where the subspaces $\sK^{0,1}$ and $\sK^{1,1}$ are spanned respectively by the vector fields $V^0_A$ and $V^1_v$ defined by
    \begin{align} \label{eq:veven}
        \<V^0_A(X),P\> & = \<[A,X],P\>, \qquad A \in \h, \qquad \text{and} \\
     \begin{split} \label{eq:vodd}
     \<V^1_v(X),P\> & =\<v, (\sqrt{t} \cot\sqrt{t})|_{t=R_X} P\> \\ 
       & = \<v, P-\frac13 R_X P - \frac1{45} R_X^2 P\> + O(\|X\|^6), \qquad v \in \m.
     \end{split}
    \end{align}
  \end{enumerate}
\end{proposition}

\begin{proof}
  Formula~\eqref{eq:symnormal} is the standard presentation of the metric tensor in geodesic normal coordinates, where we take into account that $\nabla R = 0$. Then~\eqref{eq:Hsym} follows directly.

  For~\eqref{it:JacV} one verifies that the functions $\cV^0_A=\<V^0_A(X),P\>$ and $\cV^1_v=\<V^1_v(X),P\>$ satisfy the equations $\{\cH,\cV^0_A\}=\{\cH,\cV^1_v\}=0$ and then notices that $\dim \sK^{0,1} + \dim \sK^{1,1} = \dim \h + \dim \m = \dim \g$ and that $\sK^{0,1} \cap \sK^{1,1} = 0$. 
\end{proof}

Let $(M,g)$ be a connected, simply connected globally symmetric space. For $y \in M$, the geodesic reflection $r_y:M \to M$ at the point $y$ is an isometry. Its induced action $r_y^*$ on the tensor space is an involution on each of $\sK^d(M)$, and relative to geodesic normal coordinates centred at $y$, we have $(r_y^*\cK)(X,P)=\cK(-X,-P)$. We call the $(+1)$-eigenspace (respectively, the $(-1)$-eigenspace) of $r_y^*$ the space of \emph{even} (respectively, \emph{odd}) Killing tensor fields at $y$. It is clear that, relative to any point $y \in M$, a Killing tensor field splits into the sum of an even and an odd Killing tensor field: $\cK=\frac12 (\cK + r_y^*\cK) + \frac12 (\cK - r_y^*\cK)$.

At any point $y$, this splitting defines the structure of a bi-graded associative, commutative algebra on $\sK(M)$, with the bi-gradation $\sK^{a,d}(M), \; (a,d) \in \Z_2 \times \Z_{\ge 0}$, where $\sK^{0,d}(M)$ and $\sK^{1,d}(M)$ are the spaces of even and of odd elements of $\sK^d(M)$, respectively, so that $r_y^*K=(-1)^aK$ for $K \in \sK^{a,d}(M)$. One clearly has $\sK^{a_1,d_1} \odot \sK^{a_2,d_2} \subset \sK^{a_1+a_2,d_1+d_2}$.

Under $(X,P) \mapsto (-X,-P)$, a term of degree $k$ in $X$ of the function of a contravariant tensor field of rank $d$ is multiplied by $(-1)^{k+d}$. Hence for $K \in \sK^{a,d}(M)$, only terms of degree $k \equiv a+d \pmod 2$ in $X$ occur, and so, with $b \in \{0,1\}$, $b \equiv a+d \pmod 2$, the Taylor expansion of $\cK$ relative to geodesic normal coordinates centred at $y$ is given by
\begin{equation} \label{eq:taylorK}
\cK(X,P)=\sum_{s=0}^{\infty} K_{b+2s}(X^{b+2s},P^d) \in \sK^{(d+b) \bmod 2,d}.
\end{equation}
For every $s \ge 0$, the term $K_{b+2s}$ in this expansion is a constant tensor of type $(0, b+2s+d)$ on $\m$ which is symmetric in the first $b+2s$ arguments and in the last $d$ arguments. Computing the Poisson bracket $\{\cH,\cK\}$ for $\cH$ given in~\eqref{eq:Hsym} and rearranging the terms we obtain that the tensor field $K$ is Killing if and only if the following equations are satisfied for all $s \ge 0$:
\begin{align}
\begin{gathered}\label{eq:bracketHKe}
(2s+2)K_{2s+2}(X^{2s+1},P^{d+1})
  = 2\sum_{m=0}^{s} c_{s+1-m} \Big(- 2m K_{2m}(X^{2m-1},R_X^{s+1-m} P, P^d) \\
  + d K_{2m}\big(X^{2m}, \sum_{k=0}^{s-m} R(X,R_X^k P) R_X^{s-m-k}P ,P^{d-1}\big) \Big), \quad \text{for } b=0,
\end{gathered} \\
\begin{gathered}\label{eq:bracketHKo}
(2s+1)K_{2s+1}(X^{2s},P^{d+1})
  = 2\sum_{m=0}^{s-1} c_{s-m} \Big(- (2m+1) K_{2m+1}(X^{2m},R_X^{s-m} P, P^d) \\
  + d K_{2m+1}\big(X^{2m+1}, \sum_{k=0}^{s-m-1} R(X,R_X^k P) R_X^{s-m-k-1}P ,P^{d-1}\big) \Big), \quad \text{for } b=1,
\end{gathered}
\end{align}
where the coefficients $c_m$ are given by~\eqref{eq:cm}. Equations~\eqref{eq:bracketHKe} and~\eqref{eq:bracketHKo} can be written as a single equation: for all $N \ge 1$, we have:
\begin{equation}\label{eq:bracketHKP}
  \{\tfrac12 \|P\|^2, K_{N}(X^{N},P^d)\}=-\sum_{m=1}^{\lfloor N/2\rfloor} c_m\{\<R_X^m P, P\>, K_{N-2m}(X^{N-2m},P^d)\}.
\end{equation}

\subsection{Duality}
\label{ss:dual}

Two simply connected irreducible globally symmetric spaces $(M,g)$ and $(M',g')$ are called \emph{dual}, if there is a linear isometry $\iota: T_o M \to T_{o'}M'$ (where $o \in M$ and $o' \in M'$ are arbitrary) such that for any $X,Y,Z \in T_oM$ one has $R'(\iota X,\iota Y)\iota Z = - \iota(R(X,Y)Z)$, where $R$ and $R'$ are the curvature tensors of the spaces $(M,g)$ and $(M',g')$, respectively. It is known that in a pair of dual spaces, one is of compact type and another one is of non-compact type. We extend this definition to arbitrary connected, simply connected, globally symmetric spaces, not necessarily irreducible, in the obvious way, by dualising every non-flat factor in the de Rham decomposition.

\begin{theorem} [{\cite[Theorem~2]{MN3}}]\label{t:dual}
  Let $(M,g)$ and $(M',g')$ be the dual connected, simply connected, globally symmetric spaces. Then the complexifications $\sK(M) \otimes \bc$ and $\sK(M') \otimes \bc$ are isomorphic complex, associative, commutative, graded algebras.
\end{theorem}

\begin{proof}
  For $o \in M$ and $o' \in M'$, we identify the tangent spaces $T_oM$ and $T_{o'}M'$ via a linear isometry $\iota$ such that $\iota^* R = - R'$. By~\eqref{eq:Hsym}, under this identification, the Hamiltonians $\cH$ and $\cH'$ of $M$ and of $M'$, respectively, relative to the corresponding geodesic normal coordinates, are related by $\cH'(X,P)=\cH(\ir X,P)$. It follows that $K \in \sK(M) \otimes \bc$ if and only if, over $\bc$, we have $\{\cH(X,P),\cK(X,P)\}=0$, if and only if $\{\cH(\ir X,P),\cK(\ir X,P)\}=0$, if and only if $\{\cH'(X,P),\cK(\ir X,P)\}=0$, if and only if the tensor field $K'$ defined on a normal neighbourhood $U'$ of $o'$ by $\cK'(X,P)=\cK(\ir X,P)$ belongs to $\sK(U') \otimes \bc$. The map $K \mapsto K'$ is the required isomorphism (we use Fact~\ref{it:fext} for a local-to-global argument).
\end{proof}

\begin{remark} \label{rem:dualR}
  The isomorphism between the complex algebras $\sK(M) \otimes \bc$ and $\sK(M') \otimes \bc$ constructed in the proof does not descend to an isomorphism between the real algebras $\sK(M)$ and $\sK(M')$. Instead, one has linear space isomorphisms given as follows. An element $K \in \sK^{d \bmod 2,d}(M)$ corresponding to the function $\cK(X,P)=\sum_{s=0}^{\infty} K_{2s}(X^{2s},P^d)$ is mapped to the element $K' \in \sK^{d \bmod 2,d}(M')$ corresponding to the function $\cK'(X,P)=\sum_{s=0}^{\infty} (-1)^s K_{2s}(X^{2s},P^d)$, and similarly, an element $K \in \sK^{(d+1) \bmod 2,d}(M)$ with the function $\cK(X,P)=\sum_{s=0}^{\infty} K_{2s+1}(X^{2s+1},P^d)$, to the element $K' \in \sK^{(d+1) \bmod 2,d}(M')$ with the function $\cK'(X,P)=\sum_{s=0}^{\infty} (-1)^s K_{2s+1}(X^{2s+1},P^d)$.

  Clearly, these maps preserve the dimensions of the homogeneous components and the property of being decomposable.
\end{remark}

\subsection{Products and the de Rham decomposition}
\label{ss:deRham}

As it is shown in~\cite[Theorem~1.1]{MN2}, the algebra of Killing tensor fields on the product of two connected Riemannian spaces, at least one of which is compact, is the tensor product of the algebras of Killing tensor fields on the factors (with no assumptions, an analogous statement is false even for spaces without flat factors; an explicit example is given in~\cite[Section~4]{MN2}, and the structure of the algebra of Killing tensor fields on the Riemannian product is described in~\cite[Theorem~1.3]{MN2}).

\begin{theorem} [{\cite[Theorem~1]{MN3}}] \label{t:prod}
  Let $(M,g)=(M_0,g_0) \times (M_1,g_1) \times \dots \times (M_m,g_m)$ be the de Rham decomposition of a connected, simply connected, globally symmetric space $(M,g)$, where $(M_0,g_0)$ is Euclidean and $(M_i,g_i)$ are irreducible for $i=1, \dots, m$. Then $\sK(M) = \sK(M_0) \otimes \sK(M_1) \otimes \dots \otimes \sK(M_m)$.
\end{theorem}

\begin{proof}
  By~\cite[Theorem~1.1]{MN2}, it suffices to establish the claim in the case when all the factors are noncompact (either Euclidean or irreducible of noncompact type) and there are at least two of them. But then using Theorem~\ref{t:dual} and the explicit formulas given in Remark~\ref{rem:dualR} we can pass to the dual $M'$ of $M$ which is the product of compact irreducible symmetric spaces and possibly a Euclidean factor, apply~\cite[Theorem~1.1]{MN2} to $M'$, and then pass back to $M$ using the formulas in Remark~\ref{rem:dualR} again.
\end{proof}

Theorems~\ref{t:dual} and~\ref{t:prod} imply the following useful fact.

\begin{corollary}[{cf.~\cite[Corollary~2]{MN3}}] \label{c:torus}
  Let $(M,g)$ be a connected, simply connected, globally symmetric space without flat factors, and let $X, P \in \m$ be such that $[X, P]=0$ (equivalently, $R(X,P)=0$). Then for any $K \in \sK(M)$, we have $\cK(X,P)=\cK(0,P)$, in the notation of Proposition~\ref{p:Jac}. In particular, if $\cK(0,P) = 0$, then $\cK(X,P)=0$.
\end{corollary}
\begin{proof}
  By Theorem~\ref{t:prod}, every $K \in \sK(M)$ is a sum of symmetric products of Killing tensor fields on the irreducible factors of $M$, and relative to geodesic normal coordinates which are products of geodesic normal coordinates on the factors, the function corresponding to such a product is the product of the functions corresponding to the factors. Hence it is sufficient to establish the claim assuming $M$ irreducible. Suppose $M$ is irreducible and of noncompact type, and let $M'$ be its dual. By the proof of Theorem~\ref{t:dual}, the function $\cK(\ir X,P)$ corresponds to an element of $\sK(M') \otimes \bc$, and $[X,P]=0$ if and only if $R'(X,P)=0$. Assuming the claim for $M'$ and applying it to the real and the imaginary parts of that element, we obtain $\cK(\ir tX,P)=\cK(0,P)$ for all $t \in \br$ close to $0$. By Fact~\ref{it:fanaly}, the function $z \mapsto \cK(zX,P)$ is holomorphic near $0 \in \bc$, and so it is constant near $0$. As $\exp_o$ is a diffeomorphism from $\m$ onto $M$, the function $t \mapsto \cK(tX,P)$ is real analytic on $\br$, and so it is constant, which gives $\cK(X,P)=\cK(0,P)$. We can therefore assume $M$ to be of compact type.

  As $X, P \in \m$ commute, they lie in some Cartan subspace $\t \subset \m$. The subspace $\t$ is tangent to a totally geodesic flat torus $F \subset M$ of dimension $\rk M$, and the geodesic normal coordinates restrict to affine coordinates on $F$. As $R_XP=0$, by~\eqref{eq:symnormal}, the covector $P$ at the point with coordinates $X$ corresponds to the vector $P$, which is tangent to $F$. The restriction of the Killing tensor field $K$ to $F$ is a Killing tensor field on $F$ by Fact~\ref{it:ftg}. But any Killing tensor field on a flat torus is parallel (its lift to the universal cover has polynomial components by Theorem~\ref{t:KTRn}, and these components are periodic), and so $\cK(X,P)=\cK(0,P)$.
\end{proof}

\subsection{Top slot Killing tensor fields}
\label{ss:top}

Although~\eqref{eq:bracketHKe} and~\eqref{eq:bracketHKo} are systems of linear equations in finitely many independent unknowns (by Fact~\ref{it:ffindim}, a Killing tensor field of rank $d$ is determined by the terms of degree at most $d$ in $X$ of its Taylor expansion), they are very difficult to analyse. We introduce a large enough subspace of Killing tensor fields for which these equations take an especially nice and elegant form.

Let $(M,g)$ be a connected, simply connected, globally symmetric space. Recall that a Killing tensor field $K \in \sK^d(M)$ is said to be \emph{top slot at a point $y \in M$}, if the Taylor expansion of $\cK$ at $y$ contains no terms of degree less than $d$ in $X$. Such a tensor field is even at $y$: its odd part $\frac12(K - r_y^*K)$ is also top slot at $y$, and as its Taylor expansion contains only terms of degree $k \equiv d+1 \pmod 2$ in $X$, its $d$-th jet at $y$ vanishes, so that it is zero by Fact~\ref{it:ffindim}. Hence for a top slot tensor field, the Taylor expansion given by~\eqref{eq:taylorK} has the form
\begin{equation} \label{eq:taylorKts}
\cK(X,P)=\sum_{s=0}^{\infty} K_{d+2s}(X^{d+2s},P^d),
\end{equation}

We denote $\sL^d \subset \sK^d(M)$ the space of top slot Killing tensor fields of rank $d$ at the point $o \in M$. The space $\sL^d$ is an $H$-module and is nontrivial: for example, it contains all the symmetrised products of $d$ Killing vector fields vanishing at $o$ (such Killing fields are given by~\eqref{eq:veven}).

We prove that the Taylor expansion of the top slot tensor field consists of a single homogeneous term, so that in formula~\eqref{eq:taylorKts}, $K_{d+2s}=0$ when $s>0$, and that the integrability conditions for that term take an especially nice, explicit form.

\begin{proposition}[{\cite[Proposition~2]{MN3}}] \label{p:top}
  Let $(M,g)$ be a simply connected, globally symmetric space. Then the following hold in the notation of Proposition~\ref{p:Jac}, relative to geodesic normal coordinates centred at $o$:
  \begin{enumerate}[label=\emph{(\alph*)},ref=\alph*]
    \item \label{it:top1}
    For any $K \in \sL^d$, the Taylor expansion at $o$ of the function $\cK$ is given by $\cK(X,P)=K_d(X^d,P^d)$, where $K_d(X^d,P^d)$ is a constant (covariant) tensor on $\m = T_oM$, symmetric in the first $d$ and in the last $d$ arguments.

    \item \label{it:topint}
    Conversely, let $K_d$ be a constant tensor on $\m$ which is symmetric in the first $d$ and in the last $d$ arguments, and let $K$ be the tensor field of rank $d$ defined on a normal neighbourhood of $o$ by $\cK(X,P)=K_d(X^d,P^d)$ (if $K$ is Killing, it extends uniquely to a Killing tensor field on $M$ by Fact~\ref{it:fext}).

    Then $K$ is Killing if and only if the following $d+1$ linear equations are satisfied (for $s=0$, the second term is absent): for all $s =0, \dots, d$ and all $X, P \in \m$,
    \begin{equation} \label{eq:topint}
      d \, K_d(X^{d-1},P^{d-s+1}, (R_X P)^s) + s K_d(X^d,P^{d-s}, (R_X P)^{s-1},R(X,P)P) = 0.
    \end{equation}
  \end{enumerate}
\end{proposition}

\begin{proof}
  For assertion~\eqref{it:top1}, take $K \in \sL^d$. Seeking a contradiction, suppose that $q > 0$ is the smallest number for which the term $K_{d+2q}$ of the Taylor expansion~\eqref{eq:taylorKts} is nonzero, so that $\cK(X,P)=K_d(X^d,P^d) + K_{d+2q}(X^{d+2q},P^d) + \sum_{s=q+1}^{\infty} K_{d+2s}(X^{d+2s},P^d)$, where we can also assume that $K_d \ne 0$, as otherwise $K=0$ by Fact~\ref{it:ffindim}. From~\eqref{eq:bracketHKP} with $N=d$ and $N=d+2q$ we obtain, respectively,
  \begin{gather}\label{eq:PoisKd}
    \{\tfrac12 \|P\|^2, K_d(X^d,P^d)\}= 0,\\
    \{\tfrac12 \|P\|^2, K_{d+2q}(X^{d+2q},P^d)\}=- c_q\{\<R_X^q P, P\>, K_d(X^d,P^d)\}. \label{eq:PoisKd2q}
  \end{gather}
  Act on both sides of equation~\eqref{eq:PoisKd2q} by the operator $\mathcal{A}^{2q-1}$, where $\mathcal{A}=\{\tfrac12 \|P\|^2, \cdot \}=-\sum_i p_i\pd/\pd x_i$. By~\eqref{eq:PoisKd} and the Jacobi identity we obtain that the right-hand side of the resulting equation equals $- c_q\{\mathcal{A}^{2q-1}\<R_X^q P, P\>,K_d(X^d,P^d)\}$. But $\mathcal{A}^{2q-1}\<R_X^q P, P\>=0$. Indeed, for a function $f(X)$ homogeneous of degree $2q$ in $X$ (with $P$ fixed), we have $\mathcal{A}^{2q-1}f=-(2q-1)!\,(Df)_P(X)$, where $(Df)_P$ is the differential of $f$ at the point $P$. For $f(X)=\<R_X^q P, P\>$, we have $(Df)_P(X)=\sum_{j=0}^{q-1}\<\dot{R}\,R_P^{q-1-j}P,R_P^jP\>$, where $\dot{R}=R(\cdot,X)P+R(\cdot,P)X$, as $R_P$ is symmetric. As $R_PP=0$, the terms with $j \ge 1$ vanish, and so does the term with $j=0$ when $q \ge 2$; when $q=1$, it equals $\<R(P,X)P,P\>=0$. Thus we obtain $\mathcal{A}^{2q}(K_{d+2q}(X^{d+2q},P^d))=0$. The operators $\mathcal{A}$ and $\sum_i x_i\pd/\pd p_i$ generate an action of $\slg(2)$ on the space of polynomials in $(X,P)$ of a given degree, relative to which a polynomial of bidegree $(a,b)$ in $(X,P)$ has weight $a-b$, and $\mathcal{A}$ lowers the weight by $2$. The polynomial $K_{d+2q}(X^{d+2q},P^d)$ has weight $2q$, and $\mathcal{A}^{2q}$ is injective on the space of polynomials of weight $2q$. Hence $K_{d+2q}(X^{d+2q},P^d)=0$, and as the tensor $K_{d+2q}$ is symmetric in the first $d+2q$ and in the last $d$ arguments, $K_{d+2q} = 0$, a contradiction.

  To prove assertion~\eqref{it:topint}, we use one of the equations~\eqref{eq:bracketHKe} or~\eqref{eq:bracketHKo} (depending on the parity of $d$). As $c_N \ne 0$ for all $N \ge 0$ (since $B_{2N} \ne 0$), they give that $K$ is Killing if and only if, for all $N \ge 0$,
  \begin{equation*}
    -K_d(X^{d-1},R_X^N P, P^d)+K_d(X^d,\sum_{k=0}^{N-1} R(X,R_X^k P) R_X^{N-1-k} P, P^{d-1})=0.
  \end{equation*}
  Multiplying this equation by $t^N$ and summing over $N$ from $0$ to infinity, we obtain
  \begin{equation*}
  -K_d(X^{d-1},(\id-tR_X)^{-1}P, P^d)+ t K_d(X^d, R(X,(\id-tR_X)^{-1} P) (\id-tR_X)^{-1}P, P^{d-1})=0
  \end{equation*}
  (for small $t \in \br$). Denoting $Q=(\id-tR_X)^{-1}P$ we get $-K_d(X^{d-1},Q, ((\id-tR_X)Q)^d)+ t K_d(X^d, R(X,Q) Q, ((\id-tR_X)Q)^{d-1})=0$. The terms of degree $s=0, \dots, d$ in $t$ in this polynomial equation give equations~\eqref{eq:topint}.
\end{proof}

\section{Quadratic Killing tensor fields on symmetric spaces} 
\label{s:quadratic}

Much more can be said about quadratic Killing tensor fields on symmetric spaces.

The following theorem combines the results of~\cite{MNN}, \cite{NN1} and~\cite{NN2}.

\begin{theorem} \label{t:classical}
  On a \emph{classical} irreducible symmetric space of rank greater than $1$, any quadratic Killing tensor field is decomposable.
\end{theorem}

\subsection{Tools}
\label{ss:tools2}

By Theorems~\ref{t:dual} and~\ref{t:prod} we can restrict our study to compact, irreducible symmetric spaces.

For quadratic fields, we prove that the top slot Killing tensor fields span the whole space of Killing tensor fields. This fact, together with Proposition~\ref{p:top}, provides a powerful tool for analysing the quadratic case.

\begin{theorem}[{cf.~\cite[Theorem~3]{MN3}}] \label{t:quadratic}
  Let $M$ be a compact irreducible globally symmetric space, and let $\sL^2_x$ be the space of the top slot quadratic contravariant Killing tensor fields at the point $x \in M$. The following hold:
  \begin{enumerate}[label=\emph{(\alph*)},ref=\alph*]

    \item \label{it:quadraticspan}
    The space $\sK^2(M)$ of quadratic contravariant Killing tensor fields is spanned by the union $\cup_{x \in M} \sL^2_x$.

    \item \label{it:quadratictop1}
    Relative to geodesic normal coordinates $X=(x^i)$ at a point $o \in M$ and the corresponding momenta $P=(p_i)$, the function $\cL$ on $T^*M$ corresponding to a Killing tensor field $L \in \sL^2_o$ is given by $\cL(X,P) = K(X,X,P,P)$, where $K$ is a constant tensor of type $(0,4)$ on $T_oM$ which is symmetric by its first and by its second pairs of arguments.

    \item \label{it:quadraticeqs}
    Conversely, let $K$ be a constant tensor of type $(0,4)$ on $T_oM$ which is symmetric in its first and in its second pairs of arguments, and let $L$ be the quadratic contravariant tensor field defined on a normal neighbourhood of $o \in M$ by $\cL(X,P)=K(X,X,P,P)$ relative to geodesic normal coordinates (if $L$ is Killing, it extends uniquely to a Killing tensor field on $M$ by Fact~\ref{it:fext}).

    Then $L$ is Killing if and only if $K$ satisfies the following system of linear equations: for all $X, P \in T_oM$,
    \begin{gather}
        K(X,X,X,P)=0,  \label{eq:quadraticsigma}\\
        K(X,X,P,R(X,P)P)=K(P,P,X,R(P,X)X), \label{eq:quadratic21}\\
        K(X,X,R(X,P)P,R(X,P)P)=K(P,P,R(P,X)X,R(P,X)X), \label{eq:quadratic22}
    \end{gather}
    where $R$ is the curvature tensor of $M$ at the point $o$. Identifying $T_oM$ with $\m$ we denote $\sT(\m)$ the space of tensors $K$ satisfying this system of equations.

    \item \label{it:quadraticdec}
    All quadratic Killing tensor fields on $M$ are decomposable if and only if every element $K \in \sT(\m)$ is decomposable in the sense that there exists a quadratic form $Q$ on $\h$ such that $K=K_Q$, where for all $X, P \in \m$, we have
		\begin{equation} \label{eq:KQ}
			K_Q(X,X,P,P) = Q([X,P],[X,P]).
		\end{equation}
  \end{enumerate}
\end{theorem}

\begin{proof}
  Assertion~\eqref{it:quadratictop1} is Proposition~\ref{p:top}\eqref{it:top1} for $d=2$. For assertion~\eqref{it:quadraticeqs}, by Proposition~\ref{p:top}\eqref{it:topint} for $d=2$, the tensor field $L$ is Killing if and only if equations~\eqref{eq:topint} with $s=0,1,2$ are satisfied, that is, denoting $V=R(X,P)P$ and $W=R(P,X)X=R_XP$,
  \begin{gather*}
    K(X,P,P,P)=0, \\
    2K(X,P,P,W)+K(X,X,P,V)=0, \\
    K(X,P,W,W)+K(X,X,V,W)=0,
  \end{gather*}
  for all $X, P \in \m$. The operators $\cE=\sum_i p_i\pd/\pd x_i$ and $\mathcal{F}=\sum_i x_i\pd/\pd p_i$ generate an action of $\slg(2)$ on the space of polynomials in $(X,P)$ of a given degree, relative to which a polynomial of bidegree $(a,b)$ in $(X,P)$ has weight $a-b$; the operator $\cE$ lowers the weight by $2$ and is injective on the subspace of polynomials of positive weight. For $f(X,P)=K(X,X,P,P)$, we have $\cE f=2K(X,P,P,P)$ and $\mathcal{F}f=2K(X,X,X,P)$. As $f$ has weight $0$, it is annihilated by $\cE$ if and only if it is annihilated by $\mathcal{F}$, and so the first equation is equivalent to~\eqref{eq:quadraticsigma}. Polarising~\eqref{eq:quadraticsigma} we obtain $K(X,P,P,W)+K(P,X,P,W)+K(P,P,X,W)=0$, that is, $2K(X,P,P,W)=-K(P,P,X,W)$, and so, in the presence of~\eqref{eq:quadraticsigma}, the second equation is equivalent to~\eqref{eq:quadratic21}. Finally, under the substitution $X \mapsto X+tP$, we have $V \mapsto V$ and $W \mapsto W-tV$, which gives $\cE\big(K(X,P,W,W)+K(X,X,V,W)\big)=K(P,P,W,W)-K(X,X,V,V)$. As the polynomial $K(X,P,W,W)+K(X,X,V,W)$ has bidegree $(5,3)$, and hence weight $2$, the third equation is equivalent to~\eqref{eq:quadratic22}.

  For assertion~\eqref{it:quadraticspan}, denoting $\sW^2(M)=\Span(\cup_{x \in M} \sL^2_x) \subset \sK^2(M)$, we want to prove that in fact, $\sW^2(M)=\sK^2(M)$.

  It suffices to prove that any element even at $o$ belongs to $\sW^2(M)$. Indeed, if this fact has already been established, we can further argue as follows. Let $G'$ be the subgroup of the full isometry group of $M$ generated by the reflections $r_x, \, x \in M$. The group $G'$ is compact (although it may be disconnected), and both spaces $\sK^2(M)$ and $\sW^2(M)$ are $G'$-modules, so it suffices to show that every irreducible $G'$-submodule $\sK' \subset \sK^2(M)$ lies in $\sW^2(M)$. As $\sK' \ne 0$ and $G'$ acts transitively on $M$ (the reflection in the midpoint of a geodesic segment interchanges its endpoints), there is $L \in \sK'$ with $L(o) \ne 0$. Then the element $L'=L + r_o^* L \in \sK'$ is even at $o$, and it is nonzero, as $(r_o^*L)(o)=L(o)$ for a tensor field of rank $2$. Hence $L' \in \sW^2(M)$. As $\sK'$ is irreducible and $L' \ne 0$, it is generated by $L'$, and so $\sK' \subset \sW^2(M)$.

  It remains to show that the space $\sK^{0,2}_o(M)$ of quadratic Killing tensor fields that are even at $o$ lies in $\sW^2(M)$. Subtracting from any element of $\sK^{0,2}_o(M)$ a quadratic form in the Killing vector fields $V^1_v,\, v \in \m$, given by~\eqref{eq:vodd} which are odd at $o$ we obtain an element of $\sL^2_o$ which lies in $\sW^2(M)$ by definition, and so it is sufficient to prove that $V^1_u \odot V^1_v \in \sW^2(M)$, for any $u, v \in \m$.

  Any element $V^0_A \odot V^0_A,\, A \in \h$, where $V^0_A$ is given by~\eqref{eq:veven} is already top slot at $o$. Moreover, we have $\{V^0_A, V^1_v\}=V^1_{[A,v]}$. As $\sW^2(M)$ is a $G$-module, it contains the span of all the elements $\{\{V^0_A \odot V^0_A, V^1_v\}, V^1_v\} = 2 V^1_{[A,v]} \odot V^1_{[A,v]} + 2 V^0_{A} \odot V^0_{[[A,v],v]}$. But $[[A,v],v] \in \h$, and so $V^0_{A} \odot V^0_{[[A,v],v]}$ is top slot at $o$. Hence $V^1_{[A,v]} \odot V^1_{[A,v]} \in \sW^2(M)$. It remains to show that the elements $V^1_{[A,v]} \odot V^1_{[A,v]}, \, A \in \h, \, v \in \m$, span the space of the elements $V^1_u \odot V^1_{u'}, \, u,u' \in \m$. As the map $u \odot u' \mapsto V^1_u \odot V^1_{u'}$ from $\Sym^2(\m)$ to $\sK^2(M)$ is linear, and as a quadratic form on $\m$ vanishing on a nonempty open subset of $\m$ is zero, it suffices to show that the image of the map $\Psi: \h \times \m \to \m, \; \Psi(A,v)=[A,v]$, contains a nonempty open subset of $\m$. Let $\t \subset \m$ be a Cartan subspace, and let $\m = \t \oplus \bigoplus_{\a \in \Sigma^+} \m_\a$ and $\h = \h_0 \oplus \bigoplus_{\a \in \Sigma^+} \h_\a$ be the corresponding restricted root decompositions, where $\Sigma^+$ is a set of positive restricted roots, $\h_0$ is the centraliser of $\t$ in $\h$ and, for $w \in \t$, the operator $\ad_w$ maps $\h_\a$ to $\m_\a$ and $\m_\a$ to $\h_\a$, with $\ad_w^2=-\a(w)^2\id$ on $\h_\a \oplus \m_\a$. Choose $v \in \t$ with $\a(v) \ne 0$ for all $\a \in \Sigma^+$, and $A=\sum_{\a \in \Sigma^+} A_\a$ with $0 \ne A_\a \in \h_\a$. The image of the differential of $\Psi$ at $(A,v)$ is $[\h,v]+[A,\m]$, and $[\h,v]=\bigoplus_{\a \in \Sigma^+} \m_\a$. Let $w \in \m$ be orthogonal to this image. Then $w \in \t$, and $\<[A,w],u\>=-\<w,[A,u]\>=0$ for all $u \in \m$, so that $[A,w]=0$. As $[A,w]=-\sum_{\a \in \Sigma^+} \ad_w A_\a$ with $\ad_w A_\a \in \m_\a$, we obtain $\a(w)^2A_\a=-\ad_w^2A_\a=0$, and so $\a(w)=0$, for all $\a \in \Sigma^+$. As the restricted roots span $\t^*$, we get $w=0$. Hence $\Psi$ is a submersion at $(A,v)$, and so its image contains a nonempty open subset of $\m$, which proves assertion~\eqref{it:quadraticspan}.

  For assertion~\eqref{it:quadraticdec}, choose an $\ad(\g)$-invariant inner product on $\g$ extending $\ip$ (as $M$ is irreducible, a suitable negative multiple of the Killing form of $\g$ will do), and an orthonormal basis $\{A_i\}$ of $\h$. By~\eqref{eq:veven}, $\cV^0_{A}(X,P)=\<[A,X],P\>=\<A,[X,P]\>$, and so $[X,P]=\sum_i \cV^0_{A_i}(X,P)A_i$. Hence for a quadratic form $Q$ on $\h$, the decomposable Killing tensor field $L_Q=\sum_{i,j} Q(A_i,A_j)V^0_{A_i} \odot V^0_{A_j}$ belongs to $\sL^2_o$, and $\cL_Q(X,P)=Q([X,P],[X,P])=K_Q(X,X,P,P)$. Suppose that every element of $\sT(\m)$ is of the form $K_Q$. Then by assertions~\eqref{it:quadratictop1} and~\eqref{it:quadraticeqs}, every element of $\sL^2_o$ is of the form $L_Q$, and hence is decomposable. As the isometry group of $M$ acts transitively and preserves decomposability, every element of $\sL^2_x$ is decomposable, for every $x \in M$, and so by assertion~\eqref{it:quadraticspan}, every quadratic Killing tensor field on $M$ is decomposable. Conversely, suppose that every quadratic Killing tensor field on $M$ is decomposable, and let $K \in \sT(\m)$. By assertion~\eqref{it:quadraticeqs}, $K$ defines a Killing tensor field $L \in \sL^2_o$ with $\cL(X,P)=K(X,X,P,P)$, which, by Proposition~\ref{p:Jac}\eqref{it:JacV}, can be written as $L=L_{00}+L_{01}+L_{11}$, where $L_{00}=\sum_{i,j} q_{ij}V^0_{A_i} \odot V^0_{A_j}$, $L_{01}$ is a linear combination of the tensor fields $V^0_A \odot V^1_v$, and $L_{11}=\sum_{k,l} c_{kl}V^1_{v_k} \odot V^1_{v_l}$, for a basis $\{v_k\}$ of $\m$, with $q_{ij}=q_{ji}$ and $c_{kl}=c_{lk}$. The tensor fields $L$, $L_{00}$ and $L_{11}$ are even at $o$, while $L_{01}$ is odd, and so $L_{01}=0$. Moreover, $\cL(0,P)=0$ and $\cL_{00}(0,P)=0$, while $\cL_{11}(0,P)=\sum_{k,l} c_{kl}\<v_k,P\>\<v_l,P\>$, as $V^1_v(o)=v$ by~\eqref{eq:vodd}. Hence all $c_{kl}$ vanish, so that $L=L_{00}=L_Q$ for the quadratic form $Q$ with $Q(A_i,A_j)=q_{ij}$, and therefore $K=K_Q$.
\end{proof}

Polarising~\eqref{eq:KQ} we obtain
	\begin{equation}\label{eq:KQpolar}
		K_Q(X,Y,Z,P) = \frac12 (Q([X,P],[Y,Z]) + Q([X,Z],[Y,P])),
	\end{equation}
for all $X,Y,Z,P \in \m$.

\begin{remark} \label{rem:lts}
By Fact~\ref{it:ftg}, the restriction of a Killing tensor field to a totally geodesic submanifold is again a Killing tensor field. In terms of the tensor $K$, this means that if $K \in \sT(\m)$, then its restriction to any Lie triple system $\m' \subset \m$ is an element of $\sT(\m')$. This fact can also be seen directly from equations~\eqref{eq:quadraticsigma}, \eqref{eq:quadratic21} and~\eqref{eq:quadratic22} as by definition, a Lie triple system $\m' \subset \m$ is a subspace with the property $R(\m',\m')\m' \subset \m'$.
\end{remark}

It would be extremely interesting to know if assertion~\eqref{it:quadraticspan} of Theorem~\ref{t:quadratic} still holds for Killing tensor fields of higher rank. If this were true, the space of Killing tensor fields of any rank would be described by equations~\eqref{eq:topint} in Proposition~\ref{p:top}.

\begin{question} \label{q:tophigher}
  Is it true that for any $d \ge 2$, the span of the top slot Killing tensor fields of rank $d$ taken at all points of a compact irreducible symmetric space $M$ is the whole space $\sK^d(M)$?
\end{question}

Some restriction on $M$ is necessary: for $M=\br \times S^2$, by Theorem~\ref{t:prod}, every Killing tensor field which is top slot at some point comes from a Killing tensor field on the factor $S^2$, and so the $d$-th symmetric power of the parallel vector field tangent to the factor $\br$ does not lie in the span of the top slot Killing tensor fields.

Theorem~\ref{t:quadratic} effectively reduces the problem of finding quadratic Killing tensor fields on a given symmetric space to solving a system of linear equations~(\ref{eq:quadraticsigma}, \ref{eq:quadratic21}, \ref{eq:quadratic22}).

We have two more useful facts from~\cite[Section~2.1]{MNN}.

The first one is the following ``no syzygies'' lemma similar to~\cite[Corollary~3]{EL}:
	\begin{lemma} \label{l:nosyz}
		Let $M$ be a compact, simply connected globally symmetric space. In each of the following cases:
        \begin{enumerate}[label=\emph{(\roman*)},ref=\roman*]
          \item \label{it:nosyzirred}
          $M$ is irreducible of non-constant curvature,

          \item \label{it:nosyzSpin}
          $M$ is isometric to $\Spin(3)$ or $\Spin(4)$ with a bi-invariant metric,
        \end{enumerate}
        the linear map $Q \mapsto K_Q$ defined by~\eqref{eq:KQ} is injective.
	\end{lemma}
\begin{proof}
    For assertion~\eqref{it:nosyzirred}, identify the space of Killing vector fields with $\g = \h \oplus \m$, and extend the quadratic form $Q$ on $\h$ to the quadratic form $Q'$ on $\g$ defined by $Q'(X_1+A_1,X_2+A_2) = Q(A_1,A_2)$, for $X_1, X_2 \in \m, \, A_1,A_2 \in \h$. Relative to an $\ad(\g)$-invariant inner product on $\g$ extending $\ip$, the form $Q'$ defines an element of $\Sym^2(\g)$ whose image under the natural map $\Sym^2(\g) \to \sK^2(M)$ is the Killing tensor field corresponding to $K_Q$. By~\cite[Corollary~3]{EL}, that map is injective, unless $M$ is a round sphere, which is excluded, or a compact simple Lie group $L$ with a bi-invariant metric. In the latter case, $\g = \mathfrak{l} \oplus \mathfrak{l}$, where $\mathfrak{l}$ is the Lie algebra of $L$, the subspaces $\h$ and $\m$ are the diagonal and the antidiagonal, respectively, and the kernel of that map is spanned by the element corresponding to the quadratic form $((u_1,u_2),(v_1,v_2)) \mapsto \<u_1,v_1\>-\<u_2,v_2\>$, which takes the value $2\<A,X\>$ on the pair $((A,A),(X,-X))$. As $Q'$ vanishes when one of its arguments lies in $\m$, it lies in the kernel only if $Q'=0$.

    Assertion~\eqref{it:nosyzSpin} is easy. Indeed, by~\eqref{eq:KQ} it is sufficient to show that for $m=3,4$, a quadratic form $Q$ on $\so(m)$ is zero, provided $Q(Y,Y)=0$ for all $Y$ lying in the image of the map $(X,P) \mapsto [X,P]$. But in both cases, that image is the whole algebra $\so(m)$.
\end{proof}

The second fact is as follows.

	\begin{lemma} \label{l:threecommute}
	Let $M$ be a compact, irreducible globally symmetric space. Then for any $K \in \sT(\m)$, we have $K(X_1,X_2,X_3,X_4) = 0$ provided $[X_1,X_3]=[X_2,X_3] =0$. In particular, $K(X_1,X_2,X_3,X_4) = 0$ provided $[\Span(X_1,X_2),\Span(X_3,X_4)] = 0$.
	\end{lemma}
	We note that by the algebraic symmetries~\eqref{eq:quadraticsigma}, the first statement is true for any quadruple $(X_1,X_2,X_3,X_4)$ with any one of the elements from either the first or the second pair commuting with both elements of the other pair. We also note that any tensor $K_Q$ has the claimed property, as can be seen directly from~\eqref{eq:KQpolar}.

	\begin{proof}
The weaker ``in particular'' statement follows from Corollary~\ref{c:torus}. By Theorem~\ref{t:quadratic} we obtain that for any $K \in \sT(\m)$ we have $K(X,X,P,P) = 0$ when $[X, P] = 0$, and the claim follows by polarisation using the symmetries~\eqref{eq:quadraticsigma}.

The first, stronger, statement requires some technical arguments using restricted root spaces; see~\cite[Lemma~3]{MNN}.
	\end{proof}

\subsection{Proof of Theorem~\ref{t:classical}: induction}
\label{ss:induction}

The proof of Theorem~\ref{t:classical} follows the same scheme for all irreducible classical symmetric spaces of rank at least $2$. We illustrate the steps of the proof in a particular case of the group $\Spin(m)$ with a bi-invariant metric. A similar argument, with necessary modifications, works for other spaces.

Step 0. By Theorem~\ref{t:quadratic}\eqref{it:quadraticdec} we need to show that for any $K \in \sT(\so(m))$, there exists a quadratic form $Q$ on $\so(m)$ such that~\eqref{eq:KQpolar} is satisfied.

Choose a basis for $\so(m)$ consisting of the elements $A_{ij}, \, 1 \le i < j\le m$, whose $(i,j)$-th entry is $1$, $(j,i)$-th entry is $-1$ and all the other entries are zeros. For any $r=1, \dots, m$, the subalgebra $\so(m-1)_r$ spanned by the elements $A_{ij}$ with $i,j \ne r$ corresponds to the subgroup $\Spin(m-1)_r \subset \Spin(m)$ which is a totally geodesic submanifold.

Step 1.	For a given $m$, suppose that the claim of Step 0 has already been established for all $\so(k)$ with $k < m$. Let $K \in \sT(\so(m))$. By Remark~\ref{rem:lts}, for $r=1, \dots, m$, the restriction of $K$ to $\so(m-1)_r$ is an element $K^r \in \sT(\so(m-1)_r)$, and so by the induction assumption, there exists a quadratic form $Q^r$ on $\so(m-1)_r$ such that $K^r = K_{Q^r}$. Taking $s \ne r$, we can similarly construct a quadratic form $Q^s$ on $\so(m-1)_s$. Restricting both forms $Q^r$ and $Q^s$ to the subalgebra $\so(m-2)_{rs} = \so(m-1)_r \cap \so(m-1)_s$, we obtain two quadratic forms on $\so(m-2)_{rs}$, for each of which equation~\eqref{eq:KQpolar} is satisfied, for all $X, Y, P, Z \in \so(m-2)_{rs}$. Then by Lemma~\ref{l:nosyz}, these two restrictions must coincide. We can therefore define a quadratic form $Q$ on $\so(m)$ by its coefficients relative to the chosen basis $A_{ij}$ for $\so(m)$ as follows: for $i < j$ and $k < l$, take an arbitrary $r \ne i,j,k,l$ and set $Q(A_{ij}, A_{kl}) = Q^r(A_{ij}, A_{kl})$. This construction works for $m \ge 5$, and then by the previous argument, the form $Q$ is well defined.
	
Step 2. By construction, the tensor $K' = K - K_Q \in \sT(\so(m))$ vanishes on any quadruple of elements lying in the same subalgebra $\so(m-1)_r$. We prove that $K' = 0$. Indeed, take any four basis elements $A_{i_kj_k}, \, i_k < j_k, \, k=1,2,3,4$, and denote $S=\{i_1,j_1, \dots, i_4,j_4\}$. If $m \ge 9$, then we can always choose an element $r \in \{1, \dots, m\} \setminus S$, and so $K'(A_{i_1j_1}, \dots, A_{i_4j_4})=0$ by construction, as required. In principle, this completes the induction step, leaving out only the cases $m \le 8$ to be completed by direct computation from equations~\eqref{eq:quadraticsigma}, \eqref{eq:quadratic21} and \eqref{eq:quadratic22}.

Step 3. Note however that the dimension of the space of $(0,4)$ tensors on $\so(m)$ grows as $O(m^8)$, and so to make these computations more manageable, we use some extra arguments. When $m = 8$, we have either $|S| < 8$, in which case there exists $r \notin S$ and so $K'(A_{i_1j_1}, \dots, A_{i_4j_4})=0$ by construction, or $|S| = 8$, in which case the elements $A_{i_kj_k}, \, k=1,2,3,4$, pairwise commute, and the claim follows from Lemma~\ref{l:threecommute}. Furthermore, when $m = 7$, we either have $|S| < 7$ and repeat the previous argument, or $|S| = 7$, in which case there is an element in one of the pairs $(A_{i_1j_1},A_{i_2j_2})$ or $(A_{i_3j_3},A_{i_4j_4})$ which commutes with both elements of the other pair, and we again deduce that $K'(A_{i_1j_1}, \dots, A_{i_4j_4})=0$ by Lemma~\ref{l:threecommute}. When $m = 6$, the above arguments still work for all the quadruples, except for the quadruple $(A_{12},A_{36},A_{15},A_{34})$ and those obtained from it by a permutation of the subscripts $\{1,2,3,4,5,6\}$. We can now take $X=x_1 A_{13}+x_2 A_{15}+x_3 A_{34}$ and $P = p_1 A_{12} + p_2 A_{15} - p_3 A_{56}$ in equation~\eqref{eq:quadratic21}. Then the coefficient of $x_1x_2x_3p_1p_2p_3$ in the resulting equation gives $K'(A_{12},A_{36},A_{15},A_{34})=0$, modulo all the terms which vanish by Lemma~\ref{l:threecommute}, which proves that $K' = 0$. Thus it only remains to check the base case $m=5$ of the induction, which is done by a computer-aided calculation; see Table~\ref{tab:sage}.

\subsection{Proof of Theorem~\ref{t:classical}: computations}
\label{ss:sage}

With the induction argument of Subsection~\ref{ss:induction} (with the corresponding modification for every family of compact irreducible symmetric spaces), to complete the proof of Theorem~\ref{t:classical}, one needs to verify that every element of the space $\sT(\m)$ has the form~\eqref{eq:KQ}, as given in Theorem~\ref{t:quadratic}\eqref{it:quadraticdec}, for a finite number of spaces.

The list of these spaces is given in Table~\ref{tab:sage}. We take into account:
\begin{itemize}
  \item
  the low-dimensional isomorphisms,

  \item
  the fact that quadratic Killing tensors on $\SU(6)/\Sp(3)$ are decomposable~\cite[\S~4.6]{EL}, and

  \item
  that the rank of the symmetric space must be at least $2$.
\end{itemize}

  \begin{table}[htbp]
    \centering
    \caption{Induction base spaces in Theorem~\ref{t:classical}.}
    \label{tab:sage}
    \renewcommand{\arraystretch}{1.4}
    \begin{tabularx}{0.98\textwidth}{|m{5cm}|p{7cm}|X|}
\hline
Symmetric space $M$ & Remaining cases & $\dim M$ \\ 
\hline
$\Spin(m)$ & $m = 5$ & $10$ \\ 
\hline
$\SU(m)$ & $m = 3, 5$ & $8, 24$ \\ 
\hline
$\Sp(m)$ & $m = 3, 4, 5$ & $21, 36, 55$  \\ 
\hline
$\SO(p+q)/(\SO(p)\times \SO(q))$ & $(p,q) = (2,3), (2,4),(3,3)$ & $6, 8, 9$ \\ 
\hline
$\SU(m)/\SO(m)$ & $m = 3, 5$ & $5, 14$ \\ 
\hline
$\SU(2m)/\Sp(m)$ & $m = 4, 5$ & $27, 44$ \\
\hline
$\SU(p+q)/\mathrm{S}(\mathrm{U}(p)\times \mathrm{U}(q))$ & $(p,q) = (2,3), (2,4),(3,3)$ & $12, 16, 18$ \\ 
\hline
$\Sp(m)/\mathrm{U}(m)$ & $m = 3, 4, 5$ & $12, 20, 30$ \\ 
\hline
$\Sp(p+q)/\Sp(p)\Sp(q)$ & $(p,q) = (2,2), (2,3), (2,4),(3,3)$ & $16, 24, 32, 36$ \\ 
\hline
$\SO(2m)/\mathrm{U}(m)$ & $m = 5$ & $20$ \\ 
\hline
  \end{tabularx}
  \end{table}

\begin{remark} \label{rem:sage}
  In order to be able to use the lower-dimensional isomorphisms, we consider the series of spaces in Table~\ref{tab:sage} in the order they are listed. We also note that the proof for the spaces $\SO(p+q)/(\SO(p)\times \SO(q))$ and $\SU(m)/\SO(m)$ given in~\cite{NN1} avoids the computational part, but is based on algebraic arguments, some of which are quite technically involved.
\end{remark}

The work on these cases is computer-aided.

Denote $N = \dim M$ and $N_{\h}=\dim \h$. Note that the $\SL(N)$-module of tensors of type $(0,4)$ having the symmetries~\eqref{eq:quadraticsigma} is isomorphic to the $\SL(N)$-module of algebraic curvature tensors of type $(0,4)$; in particular, it has the same dimension $N_K=\frac{1}{12}N^2(N^2-1)$. By Lemma~\ref{l:nosyz}, the map $Q \mapsto K_Q$ is injective, and so $\dim\Span(K_Q \, | \, Q \in \Sym^2 (\h)) = \frac12 N_{\h} (N_{\h}+1)$ (for a compact Lie group with a bi-invariant metric, $N_{\h}=N$). It is therefore sufficient to verify that the corank of the matrix defined by equations~\eqref{eq:quadraticsigma}, \eqref{eq:quadratic21} and~\eqref{eq:quadratic22} equals $\frac12 N_{\h} (N_{\h}+1)$. In principle, this reduces to computing the rank of a constant real matrix, but the direct approach is computationally infeasible due to a very large size of that matrix for some of the spaces in Table~\ref{tab:sage}.

Instead, we organise the computations as follows. For each symmetric space $M$ in Table~\ref{tab:sage}, we define a basis $\cB$ for the corresponding tangent space $\m = T_oM$ represented by matrices whose entries are Gaussian integers, the elements of the ring $\Z[\ir]$. Relative to the inner product $\ip$ on $\m$, the basis $\cB$ may not be orthonormal (and not even orthogonal). For every series, the lowest dimensional case can be computed directly. When the dimension increases, in most cases, we are able to use the argument explained in the induction step in Subsection~\ref{ss:induction} to construct a quadratic form $Q$ on $\h$ and the tensor $K'$ which vanishes on every quadruple of elements of $\cB$ lying in a proper Lie triple subsystem of $\m$ corresponding to a symmetric space from the same series, but of a smaller dimension. We further eliminate some unknowns using Lemma~\ref{l:threecommute} and the symmetries~\eqref{eq:quadraticsigma}. For the spaces $\SO(2m)/\mathrm{U}(m), \, \Sp(m)/\mathrm{U}(m)$ and $\SU(2m)/\Sp(m)$ we additionally use the splitting of the tensor algebra over $\m$ into the weight spaces of the action of the subgroup $(\Z_2)^{\rk H}$ of the maximal torus of $H$ (see \cite{NN2}).

Next, we use \texttt{SageMath} for the exact computations over a finite field $\F_p$, with a large prime $p \equiv 1 \pmod 4$. The field $\F_p$ contains an element $\zeta$ with $\zeta^2 = -1$. We define the ring homomorphism $\Xi_p: \Z[\ir] \to \F_p$ by $\Xi_p(\ir) =  \zeta$ and $\Xi_p(a) = a \pmod p$ for $a \in \Z$. With $p$ large enough, we get a linearly independent set of matrices $\Xi_p(\cB)$ over $\F_p$ whose Gram matrix relative to $\ip$ is non-singular. We define the unknowns $K'_{\alpha \beta \gamma \delta}=K'(E_\alpha,E_\beta,E_\gamma,E_\delta) \in \F_p$, where $E_\alpha,E_\beta,E_\gamma,E_\delta \in \Xi_p(\cB)$ and obtain a system of linear equations for these unknowns over $\F_p$ by substituting into the equations~\eqref{eq:quadratic21} and~\eqref{eq:quadratic22} a large number $N'$ of vectors $X,P \in (\F_p)^N$ all of whose components belong to $\{-2,-1,0,1,2\} \subset \F_p$. The rank $r_p$ of the matrix $M_p$ of that linear system over $\F_p$ is less than or equal to the rank over $\bc$ of the original system~\eqref{eq:quadratic21}, \eqref{eq:quadratic22}, whose coefficients lie in $\Z[\ir]$, which gives us an upper bound for the corank over $\bc$, and hence for the dimension of the space of solutions. In all the cases, this upper bound equals the dimension of the space of known solutions, namely $\frac12 N_{\h} (N_{\h}+1)$ when the system is solved for $K$, and $0$ when it is solved for the tensor $K'$ obtained by subtracting $K_Q$ as above, which completes the proof. In practice, we take $p=32749$ and $N'$ in the tens of thousands depending on a particular space, and use the \texttt{SageMath} packages of finite field arithmetic and sparse matrix computations.

\subsection{Exceptional symmetric spaces}
\label{ss:exceptional}

In view of Theorem~\ref{t:classical} (and Theorems~\ref{t:dual} and~\ref{t:prod}), to complete the classification of quadratic Killing tensor fields on symmetric spaces, one needs to determine them on \emph{exceptional} compact irreducible globally symmetric spaces. Out of $17$ such spaces ($5$ groups and $12$ spaces of type I), we know the answer only for four: $\bo P^2, \, \mathrm{E}_6 / \Ff, \, \mathrm{G}_2$ and $\mathrm{G}_2/\SO(4)$; see Table~\ref{tab:KT}. For the last two, the proof of the fact that any quadratic Killing tensor field is decomposable follows by calculations similar to those in Subsection~\ref{ss:sage} based on Theorem~\ref{t:quadratic}; the details will appear elsewhere.

\begin{question} \label{q:except}
  What are quadratic Killing tensor fields on the exceptional irreducible symmetric spaces?
\end{question}

In particular, by naively extending the sequence $\bo P^2, \, \mathrm{E}_6 / \Ff, \dots$ one may ask if indecomposable quadratic Killing tensor fields also exist on the spaces $\mathrm{E}_7 / \mathrm{E}_6 \mathrm{U}(1)$ and $\mathrm{E}_8 / \mathrm{E}_7 \Sp(1)$.

\bibliographystyle{amsalpha}

\end{document}